\documentclass[11pt,a4paper]{amsart}
\usepackage[T1]{fontenc}
\usepackage[utf8]{inputenc}
\usepackage{lmodern}
\usepackage{amssymb,mathtools}
\usepackage[hmargin=2.6cm,vmargin=2.4cm]{geometry}
\usepackage{enumitem}
\usepackage{xcolor}
\usepackage{hyperref}
\definecolor{linkcol}{rgb}{0.10,0.20,0.45}
\hypersetup{colorlinks=true,linkcolor=linkcol,citecolor=linkcol,urlcolor=linkcol}
\allowdisplaybreaks[2]
\theoremstyle{plain}
\newtheorem{thm}{Theorem}[section]
\newtheorem{prop}[thm]{Proposition}
\newtheorem{lem}[thm]{Lemma}
\newtheorem{cor}[thm]{Corollary}
\theoremstyle{definition}
\newtheorem{defn}[thm]{Definition}
\newtheorem{exa}[thm]{Example}
\newtheorem{que}[thm]{Question}
\newcommand{\doi}[1]{\href{https://doi.org/#1}{\nolinkurl{doi:#1}}}
\theoremstyle{remark}
\newtheorem{rem}[thm]{Remark}

\newcommand{\kb}{\overline{K}}
\newcommand{\A}{\mathbb{A}}
\newcommand{\F}{\mathbb{F}}
\newcommand{\Z}{\mathbb{Z}}
\newcommand{\GA}{\mathrm{GA}}
\newcommand{\JI}{\mathrm{JI}}
\newcommand{\CJ}{\mathrm{CJ}}
\newcommand{\GL}{\mathrm{GL}}
\newcommand{\TA}{\mathrm{T}}

\newcommand{\Tr}{\operatorname{Tr}}
\newcommand{\Jac}{\operatorname{Jac}}
\newcommand{\id}{\mathrm{Id}}
\newcommand{\dd}{\mathrm d}
\newcommand{\Ncal}{\mathcal N}
\setlist[enumerate]{label=\textup{(\arabic*)},itemsep=1pt}

\title[Cyclic $p$-groups in $\CJ_3$]{Cyclic $p$-groups of polynomial automorphisms\\ with constant Jacobian matrix in dimension three}
\author{El\.zbieta Adamus}
\address{Faculty of Applied Mathematics, AGH University of Krakow, al.~Mickiewicza 30, 30-059 Krak\'ow, Poland}
\email{esowa@agh.edu.pl}
\urladdr{https://orcid.org/0000-0003-3533-6279}
\author{Zbigniew Hajto}
\address{Faculty of Mathematics and Computer Science, Jagiellonian University, ul.~{\L}ojasiewicza 6, 30-348 Krak\'ow, Poland}
\email{zbigniew.hajto@uj.edu.pl}
\urladdr{https://orcid.org/0000-0002-1103-4404}
\author{Qiyue Tang}
\address{Zhili College, Tsinghua University, Beijing 100084, China}
\email{tangqy24@mails.tsinghua.edu.cn}
\urladdr{https://orcid.org/0009-0009-1480-7124}

\date{}
\hypersetup{pdftitle={Cyclic p-groups of polynomial automorphisms with constant Jacobian matrix in dimension three},
pdfauthor={El\.zbieta Adamus, Zbigniew Hajto, Qiyue Tang}}
\subjclass[2020]{Primary 14R10; Secondary 20D15, 20E45, 20C20, 13A50, 13A35}
\keywords{Polynomial automorphism, positive characteristic, constant Jacobian matrix, element of $p$-power order, conjugacy class, transfer, regular module}

\newcommand{\Cr}{\mathrm{Cr}}
\begin{document}
\begin{abstract}
Let $K$ be a field of characteristic $p>0$. We study cyclic $p$-groups
acting on affine three-space by polynomial automorphisms with constant
Jacobian matrix. For odd $p$ we prove that the largest possible order
is $p^3$, or $p^2$ if the action has a geometric fixed point.
Both bounds are attained with identity Jacobian matrix.
In characteristic two the order divides $16$.
The proof uses a transfer theorem in arbitrary dimension that bounds
the degrees of all translates of a polynomial with prescribed transfer.
For every prime $p$ we construct two infinite families of cyclic groups
of order $p^3$ with identity Jacobian matrix and polynomial invariant
rings. The groups of the first family are triangular. In each group of
the second family the subgroup of order $p$ is triangularizable, whereas
the subgroup of order $p^2$ is not, even over an algebraic closure.
The chosen generators of all these groups are conjugate over $K$ on
their common free locus and also on its reduced complement. The groups
are nevertheless pairwise nonconjugate as groups of polynomial
automorphisms, even over an algebraic closure.
\end{abstract}
\maketitle

\section{Introduction}\label{sec:intro}
How large can a cyclic $p$-subgroup of the polynomial automorphism
group of affine three-space be in characteristic $p>0$?
On the line, translation by $1$ has order $p$. In the plane,
the first coordinate may return to its initial value while the second
still moves. Indeed,
\[
 (X_1+1,X_2+X_1^{p-1})^{(p)}=(X_1,X_2-1),
 \qquad \sum_{i\in\F_p}(X_1+i)^{p-1}=-1 .
\]
The superscript $(j)$ denotes iteration. The sum records the total
change in the second coordinate during one orbit of the first.
Since this change is a nonzero translation, the order is $p^2$.
Up to the sign of a variable this is the action considered in
\cite[Remark~4.12(iv)]{FW18}.
In a unitriangular action each successive coordinate can contribute
at most one factor of $p$ to the order. This raises two questions
in dimension three.
\begin{quote}\itshape
Can a polynomial automorphism of affine three-space have order $p^4$?\par
If it has order $p^3$, must it be triangular in some polynomial coordinates?
\end{quote}

Let $K$ be a field of characteristic $p>0$. Write $\GA_n(K)$ and
$\Cr_n(K)$ for the groups of polynomial and birational automorphisms
of $\A^n_K$, respectively. The first question is the polynomial case
in dimension three of a question of Serre \cite[\S3.4]{Ser}.
Translation by $1$ on Witt vectors of length $n$ gives order $p^n$.
Dolgachev conjectured that $\Cr_n(K)$ contains no element of order
$p^{n+1}$ \cite[Conjecture~37]{Dol10} and proved this for $n=2$
\cite[Theorem~1]{Dol09}. For $\GA_2(K)$ the bound also follows from
the Jung--van der Kulk decomposition \cite{vdK,Nag72}. A finite subgroup
fixes a vertex of the associated tree \cite[I.4.3]{SerreTrees}, and
$p$-elements of either the affine or the triangular group have order
dividing $p^2$ (see the proof of Lemma~\ref{lem:fixcoord}).
The bound is also contained in Maubach's classification of the elements of
finite order of $\GA_2(K)$ \cite[Lemma~5.1]{Mau15}.

We impose a condition that allows us to differentiate the action
without introducing polynomial coefficients. We require the space of
constant one-forms to be stable. Writing $J_F$ for the Jacobian matrix, we denote the stabilizer and the kernel of its action by
\[
 \CJ_n(K)=\{F\in\GA_n(K):J_F\in\GL_n(K)\},\qquad
 \JI_n(K)=\{F\in\GA_n(K):J_F=I_n\}.
\]
For odd $p$ we rule out order $p^4$ in $\CJ_3(K)$. For every prime
we construct elements of order $p^3$ in $\JI_3(K)$ that admit no
triangular form, even over an algebraic closure $\kb$ of $K$.

The group $\CJ_n(K)$ is the differentially affine group of Edo and
Kuroda \cite[\S1.C]{EdoKur}. Every polynomial automorphism has
constant Jacobian \emph{determinant}. Constancy of the matrix means
that the nonlinear terms belong to $K[X_1^p,\ldots,X_n^p]$.
Replacing $X_1^{p-1}$ by $X_1^{p(p-1)}$ in the opening example gives
an element of $\JI_2(K)$ with the same $p$th iterate.
A geometric fixed point is a fixed point over $\kb$.

\begin{thm}[Order bounds for constant Jacobian matrices]\label{main}
Let $F\in\CJ_3(K)$ have finite $p$-power order.
\begin{enumerate}
\item If $p>2$, then $F^{(p^3)}=\id$. If $F$ has a
geometric fixed point, then $F^{(p^2)}=\id$. Both bounds are attained
in $\JI_3(K)$.
\item If $p=2$, then $F^{(16)}=\id$. If in addition $F\in\JI_3(K)$
and $F$ has a geometric fixed point, then $F^{(8)}=\id$.
\end{enumerate}
\end{thm}
Every finite-order element of $\JI_n(K)$ has $p$-power order
(Lemma~\ref{lem:primetop}). For odd $p$ the finite orders in
$\JI_3(K)$ are therefore exactly $1,p,p^2,p^3$. For $p=2$ the
examples in $\JI_3(K)$ give order $8$ and, with a fixed point,
order $4$. We do not know whether order $16$ occurs in $\CJ_3(K)$, or
whether order $8$ occurs in $\JI_3(K)$ with a geometric fixed point.

Theorem~\ref{main} bounds the exponent of every finite $p$-subgroup
of $\CJ_3(K)$. The order of such a subgroup can be arbitrarily large,
even with a common fixed point
(Section~\ref{sec:subgroups}).

\smallskip\noindent\emph{Does the order force triangularity?}
For odd $p$ the largest order in $\CJ_3(K)$ is exactly the largest
order possible for a triangular $p$-element. One might therefore
expect every action of this order to admit triangular coordinates.
The next theorem shows that this fails, and that triangularizability
is not determined by the conjugacy classes of the actions on the free
locus and on its complement.

\begin{thm}[Cyclic subgroups of order $p^3$]\label{thmC}
For every prime $p$ there are elements $F_r,T_r\in\JI_3(K)$ of order
$p^3$, indexed by $r\ge1$, with the following properties.
\begin{enumerate}
\item The groups $\langle F_r\rangle,\langle T_r\rangle$ have the same
free locus $\Omega=\{X_1^p-X_1\ne0\}$. The elements $F_r,T_r$ are all
conjugate over $K$ on $\Omega$ and also on its reduced complement.
In particular the groups are conjugate in $\Cr_3(K)$, yet they are
pairwise nonconjugate in $\GA_3(\kb)$.
\item Each $T_r$ is triangular. Even $F_r^{(p)}$ is not triangularizable
over $\kb$, although $F_r^{(p^2)}$ and $T_r^{(p^2)}$ are conjugate
in $\GA_3(K)$.
\item For each $r$ the invariant rings of $\langle F_r^{(p^2)}\rangle$
and $\langle T_r^{(p^2)}\rangle$ are equivariantly isomorphic for the
actions induced by $F_r$ and $T_r$. The isomorphism identifies the full
invariant rings and their transfer ideals. Both full invariant rings are polynomial rings, over which
$K[X_1,X_2,X_3]$ is free of rank $p^3$.
\end{enumerate}
\end{thm}
The construction rests on a single polynomial
$q=(X_1^p-X_1)^pX_2-X_3^p$. On $\Omega$ we can replace $X_2$ by $q$.
On each omitted plane $q$ reduces to $-X_3^p$ and loses all
dependence on $X_2$. Proposition~\ref{prop:nontri} shows that no other
choice of coordinates makes the action of $F_r$ triangular.

\smallskip\noindent\emph{Why the triangular bound survives.}
The key distinction is between finding three polynomials on which
the action is triangular and finding three \emph{coordinates} with
this property. The former is enough to bound the order on the smaller algebra.
The difficulty is to control what a power fixing that algebra can
still do on the full polynomial ring.

Write $\sigma u=u\circ F$. Ordinary degree can change under $\sigma$,
so we measure a polynomial by the largest degree among its translates.
We choose $f,g,h$ successively of least such degree outside the
algebra already generated, taking a fixed class modulo that algebra
at each step. This makes the action on $K[f,g,h]$ triangular.
A fixed point forces the first translation to vanish, removing one
factor of $p$ from the bound.

Suppose now that $p$ is odd and the order exceeds the proposed
bound. Some nonidentity power must then fix all three polynomials.
Their differentials are independent, so their Jacobian determinant
is nonzero. Theorem~\ref{thmB} expresses it as a transfer, the sum of the translates
of a single polynomial under the subgroup generated by that power,
with an explicit bound on their degrees. This nonzero sum forces a
Jordan block as long as the order of the subgroup in a space of
bounded orbit degree. Differentiation lowers orbit degree and gives
an upper bound on the same block. Comparing the bounds, with a
separate argument for $p=3$, rules out such an order.
In characteristic two we apply the comparison to a suitable power
of the generator.

Sections~\ref{sec:prelim} and~\ref{pre} develop the method used in
Sections~\ref{odd} and~\ref{two} and the two appendices.
The transfer theorem holds for finite groups of polynomial automorphisms
in every dimension. For a $p$-group, together with the standard criterion for a
free summand \cite[Lemma~2.3]{FW11}, it gives a copy of the regular module
in a space of polynomials of explicitly bounded orbit degree
(Corollary~\ref{cor:regular}). In Section~\ref{sec:local} we show that, for
odd $p$, an element of order $p^3$ in $\JI_3(K)$ has degree at least $3p$, and at least
$2p(p-1)$ if it is triangular. The second bound is sharp.
Section~\ref{sec:extremal} studies the first two minima at order $p^3$
and contains the proof of Theorem~\ref{thmC}.

\section{Preliminaries}\label{sec:prelim}
The order of a substitution can be read from a linear operator on
polynomials. We first record this correspondence and explain how the
Jacobian matrix controls the interaction of substitution with differentiation.

Put $A_n=K[X_1,\dots,X_n]$ and $A=A_3=K[X_1,X_2,X_3]$. We use the pullback
$\sigma_F=F^*$, so $\sigma_F(u)=u(F_1,\ldots,F_n)$ and
$\sigma_{F\circ H}=\sigma_H\sigma_F$. We write $\sigma=\sigma_F$ and
$\Delta_F=\sigma_F-\id$, as in \cite{ABCH19}. As there, $F^{(m)}$ denotes the
$m$-fold composition of $F$, $|F|$ the order of $F$, and $J_F$ the Jacobian
matrix of $F$. We identify a cyclic group with
its action by substitution. Scalar extension preserves the exact order of $F$.
For a domain $R$, $\GA_n(R)$ denotes the polynomial automorphism group
over $R$ and $\TA(R,n)$ its tame subgroup generated by affine and
triangular automorphisms. A triangular automorphism sends each variable
to a unit times itself plus a polynomial in the preceding variables
in some ordering. It is unitriangular if all these units are $1$.
A coordinate is a member of a system of $n$ polynomials generating
$A_n$. An automorphism is triangularizable over $K$ if it is conjugate
in $\GA_n(K)$ to a triangular one.

An automorphism $F$ is called Pascal finite if $\Delta_F$ is locally
nilpotent on $A_n$ \cite{ABCH19}.

\begin{lem}[Pascal finiteness {\cite{ABCH19}}]\label{lem:PF}
For $F\in\GA_n(K)$ and $s\ge0$ one has $\Delta_F^{p^s}=\sigma^{p^s}-\id$.
Hence $F$ has finite $p$-power order if and only if it is Pascal finite.
\end{lem}
\begin{proof}
The operators $\sigma$ and $\id$ commute and $\binom{p^s}{j}\equiv0\pmod p$ for
$0<j<p^s$. Conversely, if $\Delta_F$ is locally nilpotent, choose a
single $p^s$ large enough that $\Delta_F^{p^s}$ kills all $n$
coordinates. Then $\sigma^{p^s}$ fixes the generators of $A_n$.
\end{proof}

\begin{lem}[Difference ideals and fixed points]\label{lem:diffmain}
Let $F\in\GA_3(K)$ and let $R$ be a power of $\sigma=\sigma_F$. Put
\[
  \mathfrak a_R=(Ru-u:u\in A)_A=(RX_i-X_i:1\le i\le3)_A,
  \qquad \mathfrak a_F=\mathfrak a_{\sigma_F}.
\]
The ideal $\mathfrak a_F$ is proper exactly when $F$ has a geometric
fixed point. In this case no power $R$ admits a nonzero constant
increment, even after scalar extension.
\end{lem}
\begin{proof}
Expand a polynomial difference to obtain the second set of generators.
Properness is preserved and reflected by field extension, since the
quotient ring extends by tensor product. Apply the Nullstellensatz
over $\kb$ and use $\mathfrak a_R\subseteq\mathfrak a_\sigma$.
\end{proof}

\begin{lem}[Structure of $\CJ_n$]\label{lem:CJ}
\begin{enumerate}[label=\textup{(\alph*)}]
\item $F\in\JI_n(K)$ if and only if $\sigma_F$ commutes with
$\partial_{X_1},\dots,\partial_{X_n}$.
\item An automorphism $F$ has $J_F=M\in\GL_n(K)$ if and only if $F=MX+\Phi$ with
$\Phi\in K[X_1^p,\dots,X_n^p]^n$.
\item The map $F\mapsto J_F$ is a homomorphism $\CJ_n(K)\to\GL_n(K)$ with kernel
$\JI_n(K)$, split by the linear maps. Hence $\CJ_n(K)=\JI_n(K)\rtimes\GL_n(K)$.
\item If $F\in\CJ_n(K)$ has $p$-power order, then $J_F$ is unipotent. If moreover
$n\le p$, then $F^{(p)}\in\JI_n(K)$.
\end{enumerate}
\end{lem}
\begin{proof}
The chain rule reads $\partial_j(\sigma u)=\sum_i\sigma(\partial_iu)\,\partial_jF_i$.
If $J_F=I_n$, the operators commute. Conversely, testing commutation
on $u=X_i$ recovers every entry of $J_F$. A polynomial has all partial derivatives zero exactly
when it lies in $K[X_1^p,\dots,X_n^p]$, which gives (b). For constant Jacobian
matrices the chain rule gives $J_{F\circ G}=J_F\cdot J_G$, which is (c). In (d),
$(J_F)^{p^s}=I$ forces $J_F$ to be unipotent, and a unipotent $n\times n$ matrix
with $n\le p$ satisfies $(J_F)^p=I$.
\end{proof}

\begin{rem}
The two groups also have a description in terms of translations by
$T=(T_1,\ldots,T_n)$ with $T_i^p=0$. In the truncated polynomial ring,
$F(X+T)=F(X)+MT$ for $M\in\GL_n(K)$ if and only if $J_F=M$.
Compare the linear terms in $T$ in one direction and use
Lemma~\ref{lem:CJ}(b) in the other. Thus $\CJ_n(K)$ and $\JI_n(K)$
are the normalizer and centralizer of the translation action of the
group scheme $\alpha_p^n$, respectively. Indeed the primitive elements of
$K[T]/(T_1^p,\ldots,T_n^p)$ are linear, as comparison of the coefficients
of $S_i$ in $P(T+S)=P(T)+P(S)$ shows, where $S=(S_1,\ldots,S_n)$ is a
second tuple with $S_i^p=0$.
\end{rem}

\begin{lem}[Finite order in the kernel]\label{lem:primetop}
An element of $\JI_n(K)$ has finite order if and only if the degrees
of its iterates are bounded. In that case its order is a power of $p$.
\end{lem}
\begin{proof}
Assume the degrees are bounded and extend scalars to $\kb$.
The coordinates of the iterates span a finite-dimensional space on
which $\sigma$ is invertible. We show that its only eigenvalue is $1$.
Otherwise, among all eigenvectors in the polynomial ring with any
eigenvalue different from $1$, choose $u$ of least degree. Let
$\lambda\ne1$ be its eigenvalue. Every nonzero partial
derivative would have the same eigenvalue and smaller degree. Hence
$u=v^p$, and $v$ is an eigenvector with eigenvalue $\lambda^{1/p}\ne1$,
again of smaller degree. Thus $\sigma$ is unipotent on the span, and
some $p$-power of it fixes every coordinate. The other implications
are immediate.
\end{proof}
For a finite-order $F\in\CJ_n(K)$ it follows that $|F|$ is a power
of $p$ exactly when $J_F$ is unipotent. Indeed, a suitable $p$-power
of $F$ then belongs to $\JI_n(K)$.

\begin{lem}[A fixed coordinate]\label{lem:fixcoord}
Let $F\in\GA_3(K)$ have $p$-power order and suppose that $F$ fixes a coordinate
$f$ of $A$, that is, $f\circ F=f$. Then $F^{(p^2)}=\id$.
\end{lem}
\begin{proof}
Complete $f$ to a coordinate system. Then $F$ is an automorphism of the
polynomial ring in two variables over $K[f]$, hence of the polynomial ring in
two variables over $K(f)$, with the same order. Over any field of
characteristic $p$ the amalgam structure of the plane group shows that
an element of $p$-power order is conjugate to an affine or a triangular
one \cite{vdK,Nag72}, \cite[I.4.3]{SerreTrees}. An affine element of $p$-power order is given
by a unipotent matrix of size $3$, so its order divides $p$ if $p>2$ and
$4$ if $p=2$. A triangular one is unitriangular, and each of the two
variables contributes at most one factor of $p$ to its order by
Lemma~\ref{lem:extension}(1). In both cases the order divides $p^2$.
\end{proof}

All the order computations for triangular extensions use the same sum.
We record also the vanishing range needed for the sharp degree bound.

\begin{lem}[Extension by a translation]\label{lem:extension}
Let $R$ be a commutative ring of characteristic $p$, and let $S$ be an
automorphism of $R$ of order $p^a$. For $h\in R$ let $T$ be the extension of
$S$ to the polynomial ring $R[z]$ with $T z=z+h$. Put
$\Tr_S=\sum_{j<p^a}S^j$ and $M=p(p-1)$.
\begin{enumerate}
\item We have $T^{p^a}z=z+\Tr_S(h)$. Hence $|T|=p^a$ if $\Tr_S(h)=0$, and
$|T|=p^{a+1}$ otherwise.
\item Suppose that $a\ge1$ and put $S_1=S^{p^{a-1}}$. Let $u,v,e\in R$
satisfy $S_1u=u$, $S_1e=e$ and $S_1v=v+e$. Then
\[
 \Tr_S(uv^M)=-\sum_{i<p^{a-1}}S^i(ue^M),\qquad \Tr_S(u)=0,
\]
and $\Tr_S(v)=0$ if $p>2$.
\item For $t,c\in R$ and $0\le k<2(p-1)$ one has
\begin{equation}\label{eq:shortsum}
 \sum_{l\in\F_p}(t+lc)^k=
 \begin{cases}-c^{p-1}&k=p-1,\\0&k\ne p-1.\end{cases}
\end{equation}
\end{enumerate}
\end{lem}
\begin{proof}
(1) By induction $T^jz=z+\sum_{i<j}S^ih$. Thus $T^{p^a}$ is the identity on $R$
and adds $\Tr_S(h)\in R$ to $z$, so $T^{p^{a+1}}=\id$. The order of $T$ is a
multiple of $p^a$ because $T$ restricts to $S$.

For (3), use $\sum_{l\in\F_p}l^s=0$ for $0\le s<p-1$ and
$\sum_{l\in\F_p}l^{p-1}=-1$. This settles $k<p$ by expansion.
If $k=p+j<2(p-1)$, write $(t+lc)^k=(t^p+lc^p)(t+lc)^j$ for
$l\in\F_p$. Its degree in $l$ is at most $j+1<p-1$.

For (2), raising \eqref{eq:shortsum} at $k=p-1$ to the $p$th power gives
\begin{equation}\label{eq:powersum}
 \sum_{l\in\F_p}(t+lc)^M=-c^M .
\end{equation}
Write the exponents $j<p^a$ as $j=i+p^{a-1}l$ with $0\le i<p^{a-1}$ and
$0\le l<p$. Then $\Tr_S=\sum_iS^i\sum_lS_1^l$. By \eqref{eq:powersum} we have
$\sum_lS_1^l(uv^M)=u\sum_l(v+le)^M=-ue^M$. Moreover $\sum_lS_1^lu=pu=0$, and
$\sum_lS_1^lv=pv+\tfrac{p(p-1)}2e=0$ for $p>2$.
\end{proof}

\begin{exa}[Elements of order $p^n$ in $\JI_n$]\label{exa:sharp}
Let $M=p(p-1)$ and
\[
 W_n=\Bigl(X_1+1,\ X_2+X_1^M,\ X_3+X_1^MX_2^M,\ \ldots,\ X_n+\prod_{j<n}X_j^M\Bigr)
 \in\JI_n(\F_p).
\]
Then $W_n^{(p^{n-1})}=(X_1,\ldots,X_{n-1},X_n+(-1)^{n-1})$ and $|W_n|=p^n$, for
every prime $p$. This is clear for $n=1$. Let $n\ge2$ and suppose that it holds
for $n-1$. We apply Lemma~\ref{lem:extension} to the substitution $S$ by
$W_{n-1}$, with $a=n-1$, $u=\prod_{j<n-1}X_j^M$, $v=X_{n-1}$ and
$e=(-1)^{n-2}$. As $M$ is even, $e^M=1$, so the trace of the increment
$uv^M$ of $X_n$ is $-\sum_{i<p^{n-2}}S^iu$. This sum is the increment
$(-1)^{n-2}$ of $X_{n-1}$ under $W_{n-1}^{(p^{n-2})}$, which proves the
assertion. Triangular automorphisms of order $p^n$ and their invariants are
studied in \cite{Mau15}.

We write
\[
 W=W_3=(X_1+1,\ X_2+X_1^M,\ X_3+X_1^MX_2^M).
\]
It has order $p^3$, its $p$th power sends $X_2$ to $X_2-1$, and $W^{(p^2)}$
sends $X_3$ to $X_3+1$. The map $(X_1,\,X_2+X_1^p,\,X_3+X_2^M)\in\JI_3(\F_p)$
fixes the origin and has the proper difference ideal $(X_1^p,X_2^M)$. By
Lemma~\ref{lem:extension}, with $u=1$, $v=X_2$ and $e=X_1^p$, its $p$th power
is $(X_1,X_2,X_3-X_1^{pM})$, so it has order $p^2$.
\end{exa}

\section{Orbit degrees and bounded Jacobian transfer}\label{pre}
The sum in the opening example is a transfer. Its nonvanishing
shows that the second coordinate still moves when the first returns.
Here we reverse the argument. If a power of the generator still acts
nontrivially, how large a space of polynomials do we need to detect
its action by a nonzero transfer?

Throughout Sections~\ref{pre}, \ref{odd}, \ref{two} and~\ref{sec:extremal},
unless stated otherwise, $K$ is algebraically closed of characteristic $p>0$,
$F\in\CJ_3(K)$ has finite $p$-power order, $\sigma u=u\circ F$ and
$G=\langle\sigma\rangle$. All orbit degrees are taken with respect to $G$, also
when a proper subgroup is considered. Theorem~\ref{thmB} is
valid over any field. We use the same definitions in arbitrary dimension
and for any finite group of substitutions when proving it. Put
\[
 \mu(u)=\max_{\gamma\in G}\deg(\gamma u),\qquad \mu(0)=-\infty,\qquad
 V_e=\{u\in A:\mu(u)\le e\}.
\]
Here $\deg0=-\infty$. We write $A^p=\{a^p:a\in A\}$.
We allow real indices and put $V_e=0$ for $e<0$. As the maxima may be
attained at different elements of $G$, in general only an inequality holds
for products. We have $\mu(uv)\le\mu(u)+\mu(v)$ and
$\mu(u^b)=b\mu(u)$ for integers $b>0$. Each $V_e$ is $G$-stable.
For a field extension $L/K$, we have $V_e(L)=L\otimes_K V_e(K)$.
Indeed, inside the space of polynomials of degree at most $e$, membership
is defined by the vanishing of the coefficients of degree greater than
$e$ in finitely many translates. Scalar extension also preserves
intersections with a subalgebra generated by a fixed list of polynomials.
Thus successive minima for a fixed choice of preceding generators are
unchanged by scalar extension.
For $F\in\CJ_3(K)$ the chain rule gives
\[
 \nabla(\gamma u)=(J_\gamma)^t\gamma(\nabla u),\qquad
 \mu(\partial_i u)\le\mu(u)-1 .
\]
Indeed the inverse transpose has constant entries. These inequalities
persist under invertible linear changes of variables. Every $J_\gamma$
is unipotent, so $\det J_\gamma=1$. If $p\ge3$ then $\sigma^p\in\JI_3$
in the substitution convention, since $(J_F-I_3)^3=0$.

\subsection{The stable ring generated by the first two minima}
A nonconstant polynomial of least orbit degree has only constant
partial derivatives. To repeat the argument for a second polynomial,
we must exclude everything already generated by the first.
\begin{lem}[First two minima]\label{first}
Put $m=\min_{u\notin K}\mu(u)$. We can choose $f$ with $\mu(f)=m$
and then $g$ with $\mu(g)=n=\min_{u\notin K[f]}\mu(u)$ so that, in linear coordinates,
\begin{align}
 &f=X_1+s^p,\qquad \sigma f=f+\epsilon,\qquad \sigma g=g+\beta(f),\label{action}\\
 &\dd g=C(f)\dd X_1+a(f)^p\dd X_2+b(f)^p\dd X_3,\qquad (a,b)\ne(0,0).
 \label{form}
\end{align}
Here $\epsilon\in K$, $s\in A$ and $C,a,b,\beta\in K[T]$.
In particular $\sigma^{p^2}$ fixes $B=K[f,g]$ pointwise. If $\mathfrak a_\sigma\ne A$, then $\epsilon=0$ and $\sigma^p$ fixes $B$ pointwise.
\end{lem}
\begin{proof}
The operator $\sigma-1$ is nilpotent. Choose a nonzero fixed class in
$V_m/K$. Any representative $f$ has constant partial derivatives, which
cannot all vanish since taking a $p$th root would lower $m$. Normalize
$\dd f=\dd X_1$. Likewise choose a nonzero fixed class in
$V_n/(V_n\cap K[f])$. This gives \eqref{action}. All derivatives of $g$
lie in $K[f]$. Commutation of mixed partials implies that $g_{X_2},g_{X_3}$
are $p$th powers in $K[f]$.

If both vanish, then $g\in A^p[X_1]=A^p[f]$ and $g_{X_1}=C(f)$.
If $C=0$, then $g=r^p$ with $\mu(r)<n$, so $g\in K[f]$, a contradiction.
Let $C\ne0$. In the free
basis $1,f,\ldots,f^{p-1}$ over $A^p$, the derivative has no term in
$f^{p-1}$. Thus $C$ admits a primitive $P$ with no exponents divisible by
$p$. We obtain $g=P(f)+r^p$. Since $\mu(P(f))=m\deg P$ for nonzero $P$,
we have $m\deg C=\mu(g_{X_1})\le n-1$, and $\deg P=\deg C+1$ gives
$\mu(P(f))\le n-1+m<pn$. Hence $\mu(r)<n$ and $g\in K[f]$,
a contradiction. The independence of $\dd f,\dd g$ gives algebraic
independence, by differentiating a relation of least degree and taking
a $p$th root if both formal derivatives vanish.
The statements about the action follow by summing translations.
If $\mathfrak a_\sigma\ne A$, the constant $\sigma f-f$ must vanish.
\end{proof}

\subsection{A bounded preimage under the transfer}\label{sec:transfer}
We call a triple \emph{differentially independent} when its Jacobian
determinant is nonzero. The field trace can supply a rational preimage
of an invariant. To control a Jordan block we need a polynomial preimage
of bounded orbit degree.

For the next result $G$ is any finite group of substitutions, with
composition as operators. Write $\Jac$ for the Jacobian determinant
and $\chi(\gamma)=\Jac(\gamma X_1,\ldots,\gamma X_d)$.

\begin{thm}[Bounded Jacobian transfer]\label{thmB}
Let $K$ be a field of characteristic $p>0$, let $G$ be a finite group of
polynomial automorphisms of $\A^d_K$, and let $H\le G$. If
$f_1,\dots,f_d\in K[X_1,\dots,X_d]^H$ and $J=\Jac(f_1,\dots,f_d)\ne0$, then
\[
 J=\sum_{\gamma\in H}\chi(\gamma)\,\gamma(t),\qquad
 \deg(\eta t)\le\sum_{i=1}^d(\deg(\eta f_i)-1)
 \quad\text{for every }\eta\in G
\]
for a single polynomial $t\in K[X_1,\ldots,X_d]$. In particular,
$\mu(t)\le\sum_i(\mu(f_i)-1)$. If $\chi$ is trivial on $H$, as it is
for a $p$-group, then $J=\Tr_H(t)$.
\end{thm}
For the transfer and differents in modular invariant theory see
\cite{Broer,SW99}. Fleischmann and Woodcock \cite{FW11} study nonlinear
actions with surjective transfer. Here the transfer may have proper
image, and the $f_i$ need not generate the invariant ring.
The same preimage $t$ satisfies the estimate for every $\eta\in G$,
including the elements outside $H$. This gives a degree bound for the
regular summand in Corollary~\ref{cor:regular}. Independent translations give equality
in the degree bound in every dimension.

We first establish the coefficient formula used in the proof.
It extracts a coefficient while
dividing the degree by an arbitrarily large power of $p$.
\begin{lem}[Cartier's formula on top forms]\label{lem:cartier}
Let $K$ be perfect, $A=K[X_1,\dots,X_d]$ and $q=p^e$. Define the additive map
$\kappa_e\colon A\to A$ by
\[
 \kappa_e(cX^\alpha)=
 \begin{cases}
 c^{1/q}X^{(\alpha+\mathbf1)/q-\mathbf1},&
       \alpha_i\equiv q-1\pmod q\text{ for every }i,\\
 0,&\text{otherwise.}
 \end{cases}
\]
Here $\mathbf1=(1,\ldots,1)$. Then
$\deg\kappa_e(w)\le(\deg w+d)/q-d$ and
$\kappa_e(v^qw)=v\kappa_e(w)$. For any polynomial tuple $\Phi$ with
Jacobian determinant $j_\Phi=\det J_\Phi$ one has
\[
  \kappa_e\bigl(j_\Phi\,w(\Phi)\bigr)
   =j_\Phi\,(\kappa_e w)(\Phi).
\]
\end{lem}
\begin{proof}
The first assertions follow on monomials. The last identity expresses
naturality of the Cartier operator on top forms
\cite{Cartier}, \cite[Theorem~7.2]{Katz}. We give the polynomial calculation.
Write $\dd X=\dd X_1\wedge\cdots\wedge \dd X_d$. The kernel of $\kappa_1$ consists
of the coefficients of exact top forms. Indeed, it is the sum of the
images of the partial derivatives, as one sees by integrating a monomial
in any variable whose exponent is not $p-1$ modulo $p$.

In de Rham cohomology the class $\delta(a)=[a^{p-1}\dd a]$ satisfies
$\delta(ab)=a^p\delta(b)+b^p\delta(a)$ and is additive. For additivity, observe that
$(a+b)^{p-1}\dd(a+b)-a^{p-1}\dd a-b^{p-1}\dd b$ is the differential of
\[
  \sum_{j=0}^{p-2}\frac{\binom{p-1}{j}}{j+1}\,
                        a^{j+1}b^{p-1-j}.
\]
Thus $\delta(\Phi_i)=\sum_j(\partial_j\Phi_i)^p\delta(X_j)$.
Taking exterior products gives
\[
 [(\Phi_1\cdots\Phi_d)^{p-1}j_\Phi\,\dd X]
  =[(j_\Phi)^p(X_1\cdots X_d)^{p-1}\,\dd X].
\]
This proves the formula for $e=1$ and $w=(X_1\cdots X_d)^{p-1}$.
For every other monomial with all exponents below $p$, the form
$w\,\dd X$ is exact and so is its pullback. Extracting $p$th powers now
proves the formula for all polynomials. Iteration gives the assertion.
\end{proof}

\begin{proof}[Proof of Theorem~\ref{thmB}]
Work over the field of Theorem~\ref{thmB} and put $A=K[X_1,\ldots,X_d]$,
$L=\operatorname{Frac}A$ and
$\Tr_{H,\chi}(t)=\sum_{\gamma\in H}\chi(\gamma)\gamma(t)$. Write
\[
 J=\operatorname{Jac}(f_1,\ldots,f_d)\ne0,\qquad
 m_i=\mu(f_i),\qquad D=\sum_i(m_i-1).
\]
Put $B=K[f_1,\ldots,f_d]$ and $E_0=\operatorname{Frac}B$. Suppose first that $K$ is perfect. The polynomials $f_1,\ldots,f_d$ are algebraically independent. Indeed, a relation of least degree would, by differential independence, have all formal partial derivatives zero, and perfectness would allow a $p$th root of the relation, contradicting minimality. Thus $L/E_0$ is finite algebraic. The ring $(B\setminus\{0\})^{-1}A$ is a finitely generated algebraic domain over $E_0$, hence a field, necessarily $L$. Indeed, a nonzero algebraic element over a field has an inverse polynomial in that element.

Artin's independence of distinct field automorphisms shows that the field trace $\Tr_H:L\to L^H$ is nonzero. It is $L^H$-linear, so choose $v\in L$ with $\Tr_H(v)=1$. By the localization just proved, some $P\in B\setminus\{0\}$ satisfies $u=Pv\in A$. Since $H$ fixes $B$ pointwise, $\Tr_H(u)=P$.

Write $P=P_0(f_1,\ldots,f_d)$, and choose $q=p^e$ larger than $\mu(u)$
and every exponent in $P_0$. Choose a monomial $T^I$ of $P_0$ with
nonzero coefficient $c_I$. Define
\[
 S(y)=\kappa_e\left(Jy\prod_i f_i^{q-1-I_i}\right).
\]
By Lemma~\ref{lem:cartier} applied to the tuple of invariants,
$S(P)=c_I^{1/q}J$. Indeed, the only monomial that survives the
extraction in the variables $T_i$ is the one indexed by $I$.

For $\gamma\in H$ the chain rule gives $\gamma J=\chi(\gamma)^{-1}J$.
The same lemma, now applied to $\gamma$, gives
$S(\gamma y)=\chi(\gamma)\gamma S(y)$. Hence
\[
 \Tr_{H,\chi}S(u)=S(\Tr_Hu)=S(P)=c_I^{1/q}J .
\]
It remains to check the degrees. Fix $\eta\in G$ and put
$D_\eta=\sum_i(\deg(\eta f_i)-1)$. We have $\deg(\eta J)\le D_\eta$ by
the chain rule. Since $\chi(\eta)$ is a nonzero constant, the polynomials
$\eta S(u)$ and $\kappa_e((\eta J)(\eta u)\prod_i(\eta f_i)^{q-1-I_i})$
differ by a nonzero scalar factor. Therefore
\[
  \deg(\eta S(u))\le
  \frac{\deg(\eta J)+\deg(\eta u)+(q-1)D_\eta}{q}
  \le D_\eta+\frac{\mu(u)}q<D_\eta+1.
\]
The single polynomial $t=c_I^{-1/q}S(u)$ satisfies all the required
bounds simultaneously.

For arbitrary $K$, the conditions $\deg(\eta t)\le D_\eta$ are linear
equations over $K$ in the coefficients of $t$ of degree at most $D$.
The transfer equation is linear as well. A solution over $\kb$ therefore
gives one over $K$.
\end{proof}

\begin{cor}[The regular representation in bounded orbit degree]\label{cor:regular}
In the situation of Theorem~\ref{thmB} suppose that $H$ is a $p$-group, and put
$D=\max_{\eta\in G}\sum_{i=1}^d(\deg(\eta f_i)-1)$. Then the regular module $KH$ is isomorphic to a
direct summand of the $KH$-module $V_D$. In particular
\[
 |H|\le\dim_KV_D\le\binom{D+d}{d}.
\]
\end{cor}
\begin{proof}
For $\gamma\in H$ the determinant $\chi(\gamma)$ is a root of unity of
$p$-power order in $K^*$, hence equal to $1$. Theorem~\ref{thmB} gives $t\in V_D$
with $\Tr_H(t)=J\ne0$, and $V_D$ is $H$-stable. By a standard criterion, see
\cite[Lemma~2.3]{FW11}, the nonzero transfer gives a free summand. Indeed, the kernel of the
$KH$-linear map $KH\to V_D$, $\alpha\mapsto\alpha(t)$, is a left ideal that does
not contain $\sum_{h\in H}h$. As $H$ is a $p$-group, every nonzero left ideal of
$KH$ contains this element. Hence the map is injective, and it splits because
$KH$ is self-injective. Finally $V_D$ is contained in the
space of polynomials of degree at most $D$, of dimension $\binom{D+d}{d}$.
\end{proof}

\begin{exa}[Sharpness of the transfer bound]\label{exa:sharptransfer}
Let $G=H=\F_p^d$ act by independent translations, and put $f_i=X_i^p-X_i$.
Then $\mu$ is ordinary degree, $J=(-1)^d$ and $D=d(p-1)$.
The transfer of a monomial is the product of its one-variable sums.
Every monomial of degree less than $D$ has an exponent below $p-1$,
so one of these sums vanishes. At degree $D$ we have
\[
 \Tr_H\bigl((X_1\cdots X_d)^{p-1}\bigr)=(-1)^d=J .
\]
Thus the degree bound in Theorem~\ref{thmB} is sharp in every dimension.
\end{exa}

\begin{exa}[A nonlinear action with fixed points]\label{exa:nonlineartransfer}
Let $\sigma$ be the substitution by $(X_1+X_2^p,\,X_2)\in\JI_2(K)$ and let
$G=H=\langle\sigma\rangle$, a group of order $p$. It fixes every point of the
line $X_2=0$. Put $M=p(p-1)$. The polynomials
\[
 f_1=\prod_{i\in\F_p}(X_1+iX_2^p)=X_1^p-X_2^MX_1,\qquad f_2=X_2
\]
are invariant and generate $K[X_1,X_2]^H$. Indeed, $K[X_1,X_2]$ is free over
$K[f_1,f_2]$ with basis $1,X_1,\ldots,X_1^{p-1}$, so $K(f_1,f_2)$ is the field
of invariants, and $K[f_1,f_2]$ is integrally closed. The transfer vanishes
on $X_1^j$ for $j<p-1$, and
\[
 \Tr_H(X_1^{p-1})=-X_2^M=\Jac(f_1,f_2).
\]
Hence the image of the transfer is the proper ideal of $K[f_1,f_2]$ generated
by the Jacobian determinant. We have $\mu(f_1)=M+1$ and $\mu(f_2)=1$, so the
bound of Theorem~\ref{thmB} is $D=M$. It is attained by $t=X_1^{p-1}$. No
preimage of $\Jac(f_1,f_2)$ has smaller orbit degree, because the determinant
itself has degree $M$.
\end{exa}

The maximum of the sums in Corollary~\ref{cor:regular} can be
smaller than the sum of the maxima. In characteristic
two take commuting involutions $s\colon X_1\mapsto X_1+X_2^2$ and
$h\colon X_3\mapsto X_3+1$, fixing the remaining variables. Put
$G=\langle s,h\rangle$ and $H=\langle h\rangle$. For the $H$-invariants
$X_1,X_1+X_2^2+X_2,X_3^2-X_3$, the Jacobian is $1$. The first two degrees
are $1,2$ or $2,1$ on each translate. Thus $\max_\eta D_\eta=2$ while
$\sum_i(\mu(f_i)-1)=3$.

\subsection{Lower and upper bounds for Jordan blocks}
For a cyclic group the transfer detects a long Jordan block.
We bound its length from above in two ways. Both use the common
kernel of commuting $p$-nilpotent operators. The first uses the action
on that kernel, the second its dimension.

\begin{lem}[Nilpotence]\label{nil}
On a vector space let $d_1,\ldots,d_r$ be commuting operators with $d_i^p=0$.
If $T$ commutes with them and kills their common kernel, then
$T^{r(p-1)+1}=0$.
\end{lem}
\begin{proof}
For the ideal $\mathfrak m=(d_1,\dots,d_r)$ in the algebra they generate
with $1$, we have $\mathfrak m^{r(p-1)+1}=0$.
The operator $T$ takes $\operatorname{ann}(\mathfrak m^j)$ into
$\operatorname{ann}(\mathfrak m^{j-1})$ for $j\ge1$. Indeed, if $\mathfrak m^jv=0$, then
$\mathfrak m^{j-1}Tv=T(\mathfrak m^{j-1}v)=0$ by the kernel hypothesis.
Iteration gives the assertion.
\end{proof}
\noindent This is the socle filtration of a module over the truncated polynomial
algebra generated by the $d_i$. We will also use a bound in terms of
the dimension of the common kernel.

\begin{lem}\label{lem:socsize}
Let $V$ be a finite-dimensional vector space over a field of characteristic
$p$, and let $d_1,\ldots,d_r$ be commuting operators with $d_i^p=0$.
Put $t=\dim_K\bigcap_i\ker d_i$. If $T$ is nilpotent and commutes with
each $d_i$, then $T^{pt}=0$ on $V$.
\end{lem}
\begin{proof}
Let $\Lambda=K[z_1,\ldots,z_r]/(z_1^p,\ldots,z_r^p)$, with maximal ideal
$\mathfrak m=(z_1,\ldots,z_r)$. Give the dual space $V^*$ the action
$z_i=d_i^*$. The annihilator in $V$ of $\mathfrak m V^*$ is the common
kernel, so $\dim_K(V^*/\mathfrak m V^*)=t$. Lift a basis of this quotient
to generators of $V^*$ by Nakayama's lemma. Relative to the resulting
surjection $\Lambda^t\to V^*$, lift $T^*$ to a matrix $C$ over $\Lambda$.
Its reduction modulo $\mathfrak m$ represents a nilpotent operator.
Thus every coefficient of its characteristic polynomial except the leading
one belongs to $\mathfrak m$. Every element of $\mathfrak m$ has zero
$p$th power. Raising the Cayley--Hamilton identity to the $p$th power
gives $C^{pt}=0$, and the result follows by passage to the quotient.
\end{proof}

We record the degree estimate used when only the last two derivatives
are available. Put $\Ncal=\ker\partial_{X_2}\cap\ker\partial_{X_3}=A^p[f]$.
For $v\in\Ncal\cap V_E$ we have
\begin{equation}\label{extract}
 v=\sum_{i=0}^{p-1} c_i^p f^i,\qquad
 p\mu(c_i)\le E+(p-1)(m-1)-im .
\end{equation}
Indeed, for a derivation $d$ with $d^p=0$ and $dz=1$ the operator
\[
 \pi_z(v)=\sum_{j=0}^{p-1}\frac{(-z)^j}{j!}d^jv
\]
takes values in $\ker d$ by cancellation of successive terms.
On $\sum_{i<p}a_i z^i$ with $da_i=0$ it returns $a_0$ by the
binomial theorem. With $d=\partial_{X_1}$ and $z=f$ we obtain
$c_i^p=\pi_f(d^iv)/i!$. Each term with $i+j<p$ has orbit degree
at most $E-i+j(m-1)$, proving \eqref{extract}. We use the same
projection in Appendix~\ref{third}.

\begin{lem}[Transfer against nilpotence]\label{lem:crit}
Let $G$ be a finite group of polynomial automorphisms of $\A^d_K$, acting on
$K[X_1,\ldots,X_d]$ by substitution, and let $U\in G$ have order $p^b$. Put $T=U-1$ and $H=\langle U^{p^a}\rangle$ with $0\le a<b$.
Suppose $H$ fixes $f_1,\ldots,f_d$ with nonzero Jacobian determinant.
Put $D=\sum_i(\mu(f_i)-1)$. Then $T^{p^b-p^a}$ is nonzero on $V_D$.
If $e\ge1$ and $T^e$ commutes with $r$ commuting endomorphisms $d_i$ of
$V_D$ with $d_i^p=0$ and kills their common kernel, then
$p^b-p^a<e(r(p-1)+1)$.
\end{lem}
\begin{proof}
One has $\Tr_H=(U^{p^a}-1)^{p^{b-a}-1}=T^{p^b-p^a}$, which is nonzero on
$V_D$ by Theorem~\ref{thmB}. Lemma~\ref{nil} applied to $T^e$ gives
$T^{e(r(p-1)+1)}=0$ on $V_D$.
\end{proof}
\subsection{The first orbit degree moved by a power}\label{sec:degree-moved}
A minimum outside a subalgebra has its derivatives in that subalgebra.
For the transfer it is sometimes more useful to prescribe the power
that fixes all these derivatives.
\begin{defn}\label{def:degree}
For $1\ne R\in G$ define
\[
 d_R=\min\{\mu(v):v\in A,\ Rv\ne v\}.
\]
Thus $R$ fixes $V_e$ pointwise for $e<d_R$.
\end{defn}
\begin{lem}[Moved minima and exact degrees]\label{lem:minmove}
Choose $f,g$ as in Lemma~\ref{first} and put $B=K[f,g]$.
\begin{enumerate}[label=\textup{(\alph*)}]
\item Let $1\ne R\in G$ have identity Jacobian matrix. If $Rv\ne v$ and
$\mu(v)=d_R$, then
\[
 Rv-v=c^p,\qquad \mu(c)\le d_R/p,\qquad Rc=c,\qquad R^pv=v.
\]
If $\mathfrak a_R\ne A$, then $d_R\ge pm$.
\item For every $0\ne P\in K[T]$, $u\in A$ and $Q\in K[T]$,
\begin{equation}\label{lin}
   \mu(P(f)u)=m\deg P+\mu(u),\qquad
   \mu(P(f)g+Q(f))=\max\{m\deg P+n,m\deg Q\},
\end{equation}
where $\deg 0=-\infty$.
\end{enumerate}
\end{lem}
\begin{proof} (a)
Every first derivative of $v$ has orbit degree at most $d_R-1$, so all
partial derivatives of $Rv-v$ vanish. Over the algebraically closed
field under consideration this gives $Rv-v=c^p$. The degree estimate
follows from $G$-stability of the filtration. Since $\mu(c)<d_R$, the
minimality of $d_R$ implies $Rc=c$. Summing the increment $c^p$ $p$
times gives $R^pv=v$. If $\mathfrak a_R\ne A$, then $c$ cannot be a
nonzero constant. It cannot be zero either, since $Rv\ne v$. Thus
$c$ is nonconstant and $\mu(c)\ge m$, whence $d_R\ge pm$.

(b)
Every translate of $f$ has degree $m$ and the same leading form.
Consequently, for each $\gamma\in G$ and nonzero $P$,
$\deg(\gamma(P(f)))=m\deg P$. Taking the maximum over $\gamma$ gives
$\mu(P(f)u)=m\deg P+\mu(u)$.

For the second identity, if the two displayed degrees are unequal,
the term of larger degree cannot cancel. If they are equal and the
orbit degree were smaller, the leading terms of $P(\gamma f)\gamma g$
and $Q(\gamma f)$ would have to cancel for every $\gamma\in G$ with
$\deg\gamma g=n$, while any $\gamma$ with $\deg\gamma g<n$ already attains
$m\deg Q$.
Since $\gamma f$ has the same leading form as $f$, this would force
$n=m(\deg Q-\deg P)$ and a single scalar multiple of the leading form
of $f^{n/m}$ to be the leading form of every $\gamma g$. Subtracting
that scalar multiple of $f^{n/m}$ from $g$ would then lower its orbit
degree below $n$, contrary to the minimality of $g$.
\end{proof}
\begin{exa}[A complete calculation of the minima]\label{ex:explicitmin}
For $M=p(p-1)$ take $F=(X_1,X_2+X_1^p,X_3+X_2^M)$, with $\sigma$ of order $p^2$.
Put $U=\sigma^p$. We have
\[
  f=X_1,\quad g=X_2,\quad m=1,\quad n=p,\quad
  U X_3=X_3-X_1^{pM},\quad d_U=pM .
\]
Here is a useful elementary test. If a substitution preserves total degrees in the coefficient
ring, maps it into itself, and sends a variable $T$ to $T+c$ with $\deg c=D>0$, any polynomial
$P=\sum_{i=0}^j P_i T^i$ of total degree below $D$ with $j>0$
has translated degree at least $D$. In its value at $T=0$ the term
$P_jc^j$ has degree at least $jD$, while the other terms have degrees
at most $D-1-i+iD<jD$ for $i<j$. Apply this first to $U$ on $X_3$, then
to $\sigma$ on $K[X_1,X_2]$. This proves the two lower bounds. For the upper
bounds, $\mu(X_2)=p$ and each iterate of $X_3$ is $X_3$ plus a sum of powers
$(X_2+i X_1^p)^M$. In particular $d_U$ can far exceed the second minimum.
At $p=2$ we get $m=1$, $n=2$ and $d_U=4$.
\end{exa}

\section{Successive minima and the order bound in odd characteristic}\label{odd}
To apply Lemma~\ref{lem:crit} we need a nonzero Jacobian determinant
and an upper bound on its degree. Both depend on the choice of the
third polynomial. Assume $p>2$. Choose $f,g$ as in Lemma~\ref{first}
and put $B=K[f,g]$. The first two differentials are independent by
minimality. For the third, the difficulty is that a primitive in
characteristic $p$ is determined only up to a $p$th power.
Appendix~\ref{third} bounds the orbit degree of the root.
\begin{lem}[Third minimum]\label{ind}
Let $p>2$ and choose $h\in A\setminus B$ of minimum orbit degree $\ell$ outside $B$. Then $\dd f,\dd g,\dd h$ are linearly independent and $\partial_{X_1}h,\partial_{X_2}h,\partial_{X_3}h\in B$. Moreover $D=m+n+\ell-3$ satisfies $D<p\ell$.
\end{lem}

\begin{prop}[Triangular action on the successive minima]\label{prop:triminima}
Let $p>2$. There is $h\in A\setminus B$ with $\mu(h)=\ell$ and $\sigma h-h\in B$.
For every such $h$ the differentials $\dd f,\dd g,\dd h$ are linearly
independent, the subalgebra $B_3=K[f,g,h]$ is $\sigma$-stable, and
\[
 \sigma f=f+\epsilon,\qquad \sigma g=g+\beta(f),\qquad \sigma h=h+\gamma(f,g),
\]
with $\epsilon\in K$, $\beta\in K[T]$ and $\gamma\in K[T_1,T_2]$.
\end{prop}
\begin{proof}
The space $V_\ell/(V_\ell\cap B)$ is finite-dimensional, nonzero and
$G$-stable, and $\sigma-1$ is nilpotent on it. A representative $h$ of a
nonzero class fixed by $\sigma$ has the stated properties. Lemma~\ref{ind}
applies to every element of $A\setminus B$ of orbit degree $\ell$, and
Lemma~\ref{first} gives the action on $f,g$.
\end{proof}
\noindent The triangular action and differential independence can be
obtained over the original field $K$. At each step choose a nonzero fixed
class over $K$ in the indicated quotient. On extension to $\kb$ it remains
nonzero and minimal by Section~\ref{pre}, and the proofs of
Lemmas~\ref{first} and~\ref{ind} apply to these representatives. The
auxiliary $p$th roots in those proofs may require scalar extension.

The inclusion $B_3\subseteq A$ is in general proper. The map
$\Phi=(f,g,h)$ is dominant and generically finite and separable, and
$\Phi\circ F=T\circ\Phi$ with $T=(X_1+\epsilon,\,X_2+\beta(X_1),\,X_3+\gamma(X_1,X_2))$
unitriangular. Proposition~\ref{prop:nontri} shows that $F$ itself need not be
conjugate to a triangular automorphism.

\subsection{Traces for a subgroup fixing the first two minima}
If a power fixes the first two minima, its action on the third has
a very short orbit. The transfer detects the remaining action.
In characteristic three the numerical bound from three derivatives
misses a contradiction by one. We therefore track which derivatives
can survive at the last step.

\begin{lem}[The sixth power in characteristic three]\label{six}
Let $p=3$, let $V\subseteq A$ be stable under the three partial
derivatives $d_i=\partial_{X_i}$, and let $T$ be an endomorphism of $V$
commuting with the $d_i$ and killing their common kernel. Put
\[
 M_V=\{y\in V:d_2y=d_3y=d_1^2y=0\}.
\]
If $T^6V\ne0$, then $T(M_V)\ne0$. Suppose in addition that there are
$z_i\in V$ with $d_jz_i=\delta_{ij}$, $Tz_1=0$ and $Tz_2,Tz_3\in K$.
Then $T^6V\ne0$ implies $T(M_V)\not\subseteq K$.
\end{lem}
\begin{proof}
We prove both assertions by contraposition. Assume $T(M_V)\subseteq L$,
where $L=0$ in the first case and $L=K$ in the second.
For $v\in V$ write $v_j=T^jv$. By the filtration in Lemma~\ref{nil},
$d^\alpha v_j=0$ for $|\alpha|>6-j$, since $d_i^3=0$.
At the boundary $|\alpha|=6-j$ we claim that
\[
 d^\alpha v_j\in L\quad\text{if }\alpha_1=1,\qquad
 d^\alpha v_j=0\quad\text{if }\alpha_1=0 .
\]
For $j=0$ only the index $(2,2,2)$ can give a nonzero derivative
of order six. For the induction step put $y=d^\alpha v_{j-1}$.
If $\alpha_1=1$, then $d_1^2y=0$ and $d_2y,d_3y\in L$ by induction.
For $L=0$ we have $y\in M_V$. For $L=K$ subtract
$(d_2y)z_2+(d_3y)z_3$ to obtain an element of $M_V$.
In either case $Ty\in L$.
If $\alpha_1=0$, then $d_1y\in L$ and $d_2y=d_3y=0$.
For $L=0$ the common kernel hypothesis gives $Ty=0$.
For $L=K$ apply it to $y-(d_1y)z_1$ and use $Tz_1=0$.
This proves the claim. Taking $j=6$ gives $T^6v=0$.
\end{proof}

\begin{prop}\label{oddstep}
Let $p>2$ and let $h$ be as in Lemma~\ref{ind}. If $R\in G$ has identity Jacobian matrix, fixes $B$ pointwise and has order $p^2$, then
\[
 p=3,\qquad 2\ell\le 2m+n-4,\qquad Rh-h\in K^*.
\]
\end{prop}
\begin{proof}
All derivatives of $h$ lie in $B$ by Lemma~\ref{ind}. As $R$ commutes with the
derivatives, $Rh-h=b_0^p$ with $\mu(b_0)\le\ell/p<\ell$. Thus
$b_0\in B$ and $R^p$ fixes $h$. Put $D=m+n+\ell-3<p\ell$.
Every element of the common kernel of the three derivatives on
$V_D$ is a $p$th power with root of orbit degree below $\ell$.
Thus $T=R-1$ kills this kernel. Lemma~\ref{lem:crit} with $U=R$,
$b=2$, $a=e=1$ and $r=3$ gives
\[
  T^{p(p-1)}V_D\ne0,\qquad p(p-1)<3(p-1)+1 .
\]
Hence $p=3$ and $T^6V_D\ne0$. By the first assertion
of Lemma~\ref{six}, choose $y\in M_{V_D}$ with $Ty\ne0$.
Since $y_{X_2}=y_{X_3}=y_{X_1X_1}=0$, we have
$y=c_0^3+fc_1^3$. Differentiation gives $3\mu(c_1)\le D-1$,
and subtraction gives $3\mu(c_0)\le D+m-1$.
If $D+m-1<3\ell$, both roots belong to $B$, contrary to $Ty\ne0$.
It follows that $D+m-1\ge3\ell$, or
$2\ell\le2m+n-4$. In particular $\ell\le2m-4$ and $\mu(b_0)<m$,
so $b_0$ is constant.

If $b_0=0$, then the whole group $\langle R\rangle$ fixes the triple.
Theorem~\ref{thmB} now gives a nonzero trace for this group on the same
$V_D$. But its trace is $(R-1)^8$, whereas $(R-1)^7=0$. Hence
$b_0\ne0$, and $Rh-h\in K^*$.
\end{proof}

\subsection{The order bound and the role of a fixed point}
We will also use the following short calculation in studying equality.

\begin{lem}\label{lem:short}
If $p=3$ and $n<3m$, then in suitable linear coordinates
$\dd f=\dd X_1$ and $\dd g=C(f)\dd X_1+\dd X_2$, where both $C$ and
$\beta$ are affine. In particular $U=\sigma^3$ fixes $B$ pointwise.
\end{lem}
\begin{proof}
The derivative bounds in \eqref{form} give $a,b\in K$ and $\deg C\le2$.
Take $a^3X_2+b^3X_3$ as the new $X_2$. Then $g-X_2\in A^3[f]$ has derivative
$C(f)$ with respect to $X_1$. In the basis $1,f,f^2$ over $A^3$ this
derivative has no term in $f^2$. Thus $\deg C\le1$.
Since $m\deg\beta\le n$, we have $\deg\beta\le2$. Comparing the
coefficients of $\dd X_1$ in the two expressions for $\dd(\sigma g)$ gives
\[
 \beta'(T)=C(T+\epsilon)-C(T)+\lambda,\qquad \lambda\in K.
\]
The right side is constant, so $\beta$ is affine. The sum of its three
translates vanishes, and hence $Ug=g$.
\end{proof}

\begin{proof}[Proof of Theorem~\ref{main}(1)]
It suffices to exclude order $p^4$ in general and order $p^3$ in the
presence of a geometric fixed point. In either case first take a power
of the indicated order, if necessary, and then choose the filtration
and the minima for that generator $\sigma$.

Suppose first that $|\sigma|=p^4$.
Set $U=\sigma^p$ and $R=\sigma^{p^2}$. Proposition~\ref{oddstep} applies to $R$.
The only remaining case has $p=3$ and $n\le\ell\le2m-4$.
Lemma~\ref{lem:short} shows that $U$ fixes $B$ pointwise.

The derivatives of $h$ belong to $B$ and $U$ has identity Jacobian matrix.
It follows that $Uh-h$ is a cube with root of orbit degree at most
$\ell/3<m$, so $Uh-h$ is constant. Hence $Rh=U^3h=h$, contradicting
Proposition~\ref{oddstep}.

Suppose $\mathfrak a_\sigma\ne A$. By Lemma~\ref{lem:diffmain} the
hypothesis passes to powers, so it suffices to exclude order $p^3$.
Now take $R=\sigma^p$. It fixes $B$ by Lemma~\ref{first} and has identity
Jacobian matrix. Proposition~\ref{oddstep} gives $Rh-h\in K^*$, which is impossible
since $\mathfrak a_R\subseteq\mathfrak a_\sigma\ne A$.

Sharpness is Example~\ref{exa:sharp}.
\end{proof}

\subsection{The same argument in higher dimensions}
The order bound in three variables applies over a rational function field.
This gives a direct reduction whenever one coordinate is translated.
\begin{cor}[A translated linear form in dimension four]\label{cor:JI4}
Let $p>2$ and let $F\in\CJ_4(K)$ have finite $p$-power order.
Suppose there is a nonzero linear form $l$ with $l\circ F=l+c$,
where $c\in K$. Then $|F|$ divides $p^4$. If $c=0$, it divides
$p^3$. Both bounds are sharp in $\JI_4(K)$.
\end{cor}
\begin{proof}
After a linear change of coordinates, take $l=X_1$. Put $R=F$ when
$c=0$ and $R=F^{(p)}$ otherwise. Then $R$ fixes $X_1$ and has constant
Jacobian matrix with first row $(1,0,0,0)$. Its lower right block
is therefore invertible. Extending scalars from $K[X_1]$ to $K(X_1)$
gives an element of $\CJ_3(K(X_1))$ of the same order.
Theorem~\ref{main}(1) yields $R^{(p^3)}=\id$. For $c=0$ one may fix
$X_1$ and use Example~\ref{exa:sharp} on the other variables.
For $c=1$ the element $W_4$ of Example~\ref{exa:sharp} gives equality.
\end{proof}

The proof in dimension three separates into a choice of polynomials
and a bound on a nilpotent operator. The latter argument works in
arbitrary dimension when the characteristic exceeds the dimension.

\begin{prop}[A conditional bound in dimension $d$]\label{prop:conditional}
Let $p>d\ge2$ and let $F\in\CJ_d(K)$ have finite $p$-power order.
When $d=2$, assume also that $F\in\JI_2(K)$. Put $B_0=K$, and
suppose that there are $f_1,\ldots,f_d$ with
$\mu(f_i)=m_i=\min\{\mu(u):u\notin B_{i-1}\}$, $B_i=K[f_1,\ldots,f_i]$,
$\sigma f_i-f_i\in B_{i-1}$, and $\dd f_1,\ldots,\dd f_d$ linearly
independent. Then $|F|\mid p^d$, and $|F|\mid p^{d-1}$ if $F$ has a
fixed point over $\kb$.
\end{prop}
\begin{proof}
We may extend scalars to $\kb$ by the description of $V_e$ in
Section~\ref{pre}. Put $j=d$ in general and $j=d-1$ in the presence
of a geometric fixed point. In the latter case $\sigma f_1-f_1$ is a
constant that vanishes at the fixed point. Since each successive
increment lies in the preceding algebra, induction shows that
$\sigma^{p^j}$ fixes $B_d$ and $\sigma^{p^{j-1}}$ fixes $B_{d-1}$.

Suppose $|F|=p^b$ with $b>j$. On $V_D$ with $D=\sum_i(m_i-1)<pm_d$
the common kernel of the $d$ partial derivatives consists of $p$th
powers with roots in $B_{d-1}$ by minimality. It is fixed by
$\sigma^{p^{j-1}}$. This power has identity Jacobian matrix by
Lemma~\ref{lem:CJ}(d) if $d\ge3$, and by hypothesis if $d=2$.
Lemma~\ref{lem:crit} with $U=\sigma$, $a=j$, $e=p^{j-1}$ and $r=d$
gives
\[
 p^j(p-1)\le p^b-p^j<p^{j-1}\bigl(d(p-1)+1\bigr).
\]
This contradicts $(p-d)(p-1)\ge1$.
\end{proof}
For $p>d\ge4$ it would therefore suffice to find successive
minima with independent differentials among the representatives
of fixed classes at each step. At $p=d=3$ even the numerical
comparison requires the additional argument of Lemma~\ref{six}.

\section{Characteristic two and geometric fixed points}\label{two}
Assume $p=2$ and $F\in\CJ_3(K)$. We keep the filtration of
$G=\langle\sigma\rangle$ throughout. Although $\sigma$ need not
commute with the partial derivatives, its fourth power does. Its
square already commutes with the two derivatives transverse to $f$.
Indeed $J_F$ fixes the covector $\dd f=\dd X_1$ under pullback.
Thus $N=J_F-I_3$ maps $K^3$ into $\ker\dd f$, and its restriction
to this plane has square zero. Hence $J_F^2=I_3+N^2$ acts trivially
on the plane, as required by the chain rule.

The proof of independence for three
successive minima in odd characteristic no longer applies. Instead we
choose a polynomial of least orbit degree among those moved by a
specified power $R$. Write $D_0=m+n-2$. When $R$ has identity Jacobian matrix and fixes $B$ pointwise, Lemma~\ref{lem:minmove}(a) supplies a third polynomial fixed by $R^2$.
The problem is to make the three differentials independent.

For two commuting square-zero derivatives $d_1,d_2$,
Lemma~\ref{nil} gives $T^3=0$ when $T$ commutes with them and
kills their common kernel. What if we need $T^2=0$?
If $d_1d_2v=0$, both $d_iv$ lie in the common kernel, and hence
$Tv$ lies there too. Thus $T^2v=0$. The distinction is real.
On $(K[a,b]/(a^2,b^2))^2$ take $d_1,d_2$ to be multiplication by
$a,b$ and $T=aE_{12}+bE_{21}$. Then $T$ kills the common kernel
but $T^2=abI_2\ne0$. This is why the mixed derivative occurs below.

\subsection{A large moved degree and the fixed point case}
In the next two lemmas $R\ne1$ is a power of $\sigma$ with identity
Jacobian matrix.

\begin{lem}[Transverse kernel]\label{lem:transverse}
Let $R$ fix $B$ pointwise and suppose $A_1=g_{X_2}\ne0$. Put $B_1=g_{X_3}$ and $\delta=A_1\partial_{X_3}-B_1\partial_{X_2}$. Let $E\ge0$, and suppose that $R$ fixes $\Ncal\cap V_{E+n-1}$ pointwise. Then
\begin{enumerate}
\item $R$ fixes $\ker\delta\cap V_E$ pointwise.
\item $R$ fixes $\delta(V_E)$ pointwise.
\item $(R-1)^2V_E=0$.
\end{enumerate}
\end{lem}
\begin{proof}
Since $A_1,B_1\in K[f]^2$ have zero derivatives and $\partial_{X_2}^2=\partial_{X_3}^2=0$, one checks
\[
 u\in\ker\delta\ \Longrightarrow\ u_{X_2},\ A_1u-gu_{X_2}\in\Ncal,\qquad
 t\in A\ \Longrightarrow\ t_{X_2X_3},\ \delta t-gt_{X_2X_3}\in\Ncal .
\]
For $u,t\in V_E$ these four polynomials lie in $V_{E+n-1}$, so $R$ fixes them. As $R$ fixes $g$, $A_1$ and $B_1$, we get $A_1(Ru-u)=0$, which is (1), and $R(\delta t)=\delta t$, which is (2). Finally $R$ commutes with $\delta$, so $\delta(R-1)t=(R-1)\delta t=0$. Thus $(R-1)t\in\ker\delta\cap V_E$, and (1) gives (3).
\end{proof}

\begin{lem}[The large-degree case]\label{large}
Suppose $R$ fixes $B$ pointwise and $d=d_R>D_0$. Then $R^4=1$.
\end{lem}
\begin{proof}
Choose $v$ attaining $d$ with $Rv\ne v$. We show that
$\Jac(f,g,v)\ne0$. Interchange $X_2,X_3$ so that $A_1=g_{X_2}\ne0$. Then
$\Jac(f,g,v)=\delta v$ in the notation of Lemma~\ref{lem:transverse}.
By \eqref{extract} with $p=2$, the coefficients $c_0,c_1$ of an element of
$\Ncal\cap V_{d+n-1}$ have orbit degree at most $(d+n+m-2)/2<d$, so $R$
fixes $\Ncal\cap V_{d+n-1}$. If $\delta v=0$, Lemma~\ref{lem:transverse}(1)
with $E=d$ gives $Rv=v$, a contradiction.

Set $D=m+n+d-3<2d$. Every square in $V_D$ has root of orbit degree
below $d$, so $R$ fixes the common kernel of all three derivatives.
Lemma~\ref{nil} yields $(R-1)^4=0$ on $V_D$. If $R^4\ne1$, the subgroup
of order two of $\langle R\rangle$ is contained in $\langle R^4\rangle$.
It fixes $f,g,v$ since $R^2v=v$, and acts trivially on $V_D$.
Its trace vanishes there, contrary to Theorem~\ref{thmB}.
\end{proof}

\begin{lem}[The case of two small minima]\label{lem:gapfix}
Suppose $F\in\JI_3(K)$, $\mathfrak a_\sigma\ne A$ and $n<2m$. Then $\sigma^4=1$.
\end{lem}
\begin{proof}
We have $\sigma f=f$. The derivatives of $g$ belong to $K[f]$,
so $\sigma g-g$ is a square. Its root has orbit degree below $m$,
and a constant increment must vanish. Thus $\sigma$ fixes $B$.
Moreover $g_{X_2},g_{X_3}$ are constants by \eqref{form}, since $n-1<2m$.
The polynomial $g_{X_1}=C(f)$ has $\deg C\le1$ and $C'=0$ by $g_{X_1X_1}=0$.
Choose linear coordinates with $\dd f=\dd X_1$, $\dd g=\dd X_2$.

Suppose that $\sigma^4\ne1$. By Lemma~\ref{large} we have
$d=d_\sigma\le D_0$. The estimate $d\ge2m$ alone would not give
a contradiction, since $m+n-2$ can be at least $2m$.
Choose a maximal ideal $\mathfrak m$ containing $\mathfrak a_\sigma$,
and subtract the residue of $f$ so that $f\in\mathfrak m$.
We have $f\notin\mathfrak m^2$ by $\dd f=\dd X_1$.
Each coordinate increment is the square of an element of $\mathfrak m$, so
$\mathfrak a_\sigma\subseteq\mathfrak m^2$. For $U=\sigma^2$ this gives
\[
             \mathfrak a_U\subseteq\mathfrak m^4 ,
\]
since $(\sigma-1)(b^2)=((\sigma-1)b)^2$.

Take $v$ attaining $d$ with $\sigma v\ne v$.
Lemma~\ref{lem:minmove}(a) gives $\sigma v-v=c^2$ and $Uv=v$.
As $\mu(c)\le D_0/2<n$ and $D_0/2<2m$, we have $c\in K[f]$ of
degree at most one in $f$. Thus $c$ is a nonzero multiple of $f$.
If $v_{X_3}=0$, then
\[
               v\in A^2[X_1,X_2]=A^2[f,g].
\]
Here $f-X_1,g-X_2$ are squares. Since $\sigma$ fixes $f,g$, its difference
on this ring lies in $\mathfrak m^4$, contrary to $c^2\notin\mathfrak m^4$.

We may now choose $w\in A^U$ of least orbit degree with $w_{X_3}\ne0$.
The preceding paragraph gives $\mu(w)\le d$. Every first derivative of
$w$ belongs to $A^U$ and has smaller orbit degree. Hence every first
derivative of $w_{X_3}$ vanishes. Write $w_{X_3}=b^2$. Again
$\mu(b)\le(D_0-1)/2<n$ and $\mu(b)<2m$, so $b$ is affine in $f$.
But $f,g,w$ are fixed by the nontrivial group $\langle U\rangle$.
Theorem~\ref{thmB} gives
\[
     0\ne b^2=\Jac(f,g,w)\in\Tr_{\langle U\rangle}(A)
                        \subseteq\mathfrak a_U\subseteq\mathfrak m^4 .
\]
The trace inclusion follows by reducing all translates modulo
$\mathfrak a_U$ and using $2\mid|U|$. A nonzero affine polynomial
in $f$ has order of vanishing at most one at $\mathfrak m$. This is the contradiction.
\end{proof}

\subsection{The two order bounds}
We first treat the range $n>3m/2$. Here the same argument applies
to $S=\sigma^2$ in general and to $S=\sigma$ when $J_F=I_3$ and
$\sigma f=f$.

\begin{lem}[A low-degree kernel]\label{low}
If $n>3m/2$ and $E=n+(3m-7)/2$, then
\[
 \Ncal\cap V_{D_0}\subseteq K[f],\qquad \Ncal\cap V_E\subseteq K[f].
\]
\end{lem}
\begin{proof}
Put $e=\max\{D_0,E\}$. If $n\ge5m/2$, then $e+m-1<2n$
and both roots in \eqref{extract} belong to $K[f]$.
For $3m/2<n<5m/2$ we have $e<\min\{4m,2n\}$.
Write $s=c_0^2+fc_1^2\in\Ncal\cap V_e$. Since $s_{X_1}=c_1^2$,
we have $\mu(c_1)<\min\{2m,n\}$, so $c_1$ is affine in $f$.
Thus $2\mu(c_0)\le\max\{e,3m\}<2n$ and $c_0\in K[f]$ as well.
\end{proof}

The mixed derivative lets us use a larger subgroup for the transfer.
A minimum $v$ moved by $U$ is fixed by $U^2$, but each first
derivative of $v$ is already fixed by $U$.

In the next two lemmas assume $n>3m/2$. Let $S\in G$ fix $f$
and commute with $\partial_{X_2},\partial_{X_3}$. Suppose $U=S^2$
has identity Jacobian matrix and fixes $B$ pointwise.

\begin{lem}[A mixed derivative]\label{mixed}
If $Uv\ne v$ and $\mu(v)=d_U\le D_0$, then $v_{X_2X_3}\ne0$.
At least one of $w=v_{X_2},v_{X_3}$ satisfies $\Jac(f,g,w)\ne0$,
and both are fixed by $U$.
\end{lem}
\begin{proof}
The first derivatives of $v$ are fixed by $U$ by minimality.
If $v_{X_2X_3}=0$, then $v_{X_2},v_{X_3}\in\Ncal\cap V_{D_0}\subseteq K[f]$
by Lemma~\ref{low}, since $\partial_{X_i}^2=0$. As $Sf=f$ and $S$
commutes with these two derivatives, $(S-1)v$ also lies in
$\Ncal\cap V_{D_0}\subseteq K[f]$. This gives
$(U-1)v=(S-1)^2v=0$, a contradiction.
Writing $q=v_{X_2X_3}$, we have
\[
 \Jac(f,g,v_{X_2})=g_{X_2}q,\qquad
 \Jac(f,g,v_{X_3})=-g_{X_3}q .
\]
At least one is nonzero by \eqref{form}.
\end{proof}

\begin{lem}\label{lem:twobounds}
Under the preceding assumptions, $S^8=1$.
\end{lem}
\begin{proof}
Suppose $|S|\ge16$, so $|U|\ge8$. By Lemma~\ref{large},
$d=d_U\le D_0$. Choose $v$ of orbit degree $d$ moved by $U$.
By Lemma~\ref{mixed} we may take a derivative $w$ of $v$ with
$\Jac(f,g,w)\ne0$.
This gives a triple fixed by \emph{all} of
$\langle U\rangle$, with
\[
 D=m+n+\mu(w)-3\le m+n+d-4\le 2m+2n-6 .
\]
Thus the transfer for $\langle U\rangle$ must be nonzero on $V_D$.

To see the contradiction, take $s=c_0^2+f c_1^2\in\Ncal\cap V_D$.
By \eqref{extract} both roots belong to $V_E$, where
\[
 \frac{D+m-1}{2}\le n+\frac{3m-7}{2}=E .
\]
On $V_E$, $S$ fixes the common kernel of $\partial_{X_2},\partial_{X_3}$
by Lemma~\ref{low} and $Sf=f$. Lemma~\ref{nil} gives
$(S-1)^3=0$ there. Thus $S^4=U^2$ fixes $c_0,c_1$, so $U^2$
fixes $\Ncal\cap V_D$. Lemma~\ref{lem:crit} on $V_D$ with $a=0$, $e=2$ and $r=2$ now gives
\[
               7\le |U|-1<2(2+1)=6,
\]
a contradiction.
\end{proof}

When $n\le3m/2$ the two roots in \eqref{extract} need no longer
belong to $K[f]$. The next lemma uses the small dimension of the
space of their possible increments. Its proof is in Appendix~\ref{app:two}.

\begin{lem}[Two close minima]\label{lem:smallCJ}
If $n\le3m/2$ and $F\in\CJ_3(K)$ has $2$-power order, then
$\sigma^{16}=1$.
\end{lem}

\begin{proof}[Proof of Theorem~\ref{main}(2)]
For $n>3m/2$ take $S=\sigma^2$. Then $Sf=f$ and $U=\sigma^4$
fixes $B$. The required commutations follow from the opening paragraph
of this section. Lemma~\ref{lem:twobounds} gives $\sigma^{16}=1$.
For $n\le3m/2$ apply Lemma~\ref{lem:smallCJ}.

Suppose now that $F\in\JI_3(K)$ has a geometric fixed point.
Then $\sigma f=f$ and $\sigma^2$ fixes $B$. If $n\ge2m$,
Lemma~\ref{lem:twobounds} with $S=\sigma$ gives $\sigma^8=1$.
If $n<2m$, Lemma~\ref{lem:gapfix} gives the stronger bound $\sigma^4=1$.
\end{proof}

For the identity Jacobian subgroup there is a shorter proof in the
range $n<2m$, independent of Appendix~\ref{app:two}. On $V_{D_0}$
the common kernel of the three derivatives consists of squares $w^2$
with $\mu(w)\le D_0/2<\min\{n,2m\}$. Thus $w\in K+Kf$.
By Lemma~\ref{lem:socsize}, $(\sigma-1)^4=0$ on $V_{D_0}$.
Consequently $R=\sigma^4$ fixes both $B$ and $V_{D_0}$ pointwise.
If $R\ne1$, then $d_R>D_0$ and Lemma~\ref{large} gives $R^4=1$.

\subsection{The degree of a moved polynomial and the local rank}
For the rest of the analysis in characteristic two assume $F\in\JI_3(K)$.
We ask how the first degree moved by a power is related to the order
of vanishing of the increments at a fixed point.

\begin{prop}\label{bridge}
In characteristic two, if $R\in G\le\JI_3$ fixes $B$ and has order at
least $4$, then
\[
                        d_R\le 2m+2n-5 .
\]
In particular a putative element $\sigma\in\JI_3$ of order $16$ must
satisfy this inequality for $R=\sigma^4$, whether or not $\sigma f=f$.
If $\sigma$ has order $8$ and preserves the maximal ideal $(X_1,X_2,X_3)$, then
\[
              \max\{2m,\,1+3r(F)\}\le d_{\sigma^2}\le 2m+2n-5,
 \qquad r(F)=\min_i\operatorname{ord}_0(F_i-X_i)-1 .
\]
\end{prop}
\begin{proof}
Suppose $d=d_R>2m+2n-5=2D_0-1$. As $d$ and $D_0$ are integers, $d\ge2D_0$, and together with $d\ge1$ this gives $d>D_0$.
Choose $v$ attaining $d$ as in Lemma~\ref{large}, with $A_1=g_{X_2}\ne0$.
Its proof gives a triple $f,g,v$ fixed by $R^2$ with nonzero Jacobian determinant. Put
$D=m+n+d-3$. By \eqref{extract}, twice the orbit degree of either coefficient $c_i$ for
an element of $\Ncal\cap V_{D+n-1}$ is at most
\[
                D+n-1+m-1=d+2m+2n-5<2d ,
\]
so $R$ fixes $\Ncal\cap V_{D+n-1}$. Lemma~\ref{lem:transverse}(3) with
$E=D$ gives $(R-1)^2V_D=0$. This contradicts Theorem~\ref{thmB} for
the order-two subgroup of $\langle R^2\rangle$, whose trace is a power
$(R-1)^{N/2}$ with $N=|R|\ge4$.

For the local assertion, $\sigma^2$ fixes $B$ and $d_{\sigma^2}\ge2m$.
Write $F=X+H$ at the origin. Every component of $H$ is a square
over $\overline{K}$, and $\sigma-1$ raises the order of vanishing of a
square by at least $2r(F)$. Thus each component of $F^{(2)}-X$ has order of
vanishing at least $1+3r(F)$. Any nonzero $(\sigma^2-1)v$ belongs to the ideal
of these increments, and its orbit degree is at most $\mu(v)$.
\end{proof}
\noindent The argument for the local assertion uses only that $\sigma^2\ne1$ and
that $F$ fixes the origin. The lower bound $1+3r(F)$ is attained by
the map of Example~\ref{ex:explicitmin} at $p=2$, where $r(F)=1$ and
$d_{\sigma^2}=4$.

\subsection{Necessary conditions for order eight}\label{sec:remainingtwo}
\begin{prop}[Necessary conditions at order eight]\label{prop:order8test}
Let $F\in\JI_3(K)$ have order $8$ with $\mathfrak a_\sigma\ne A$ and
put $U=\sigma^2$, $d=d_U$. Then
\[
      m\ge4,\qquad n\ge2m,\qquad n+1\le d\le 2m+2n-5 .
\]
If $d\le D_0=m+n-2$, then for each $v$ attaining $d$
with $Uv\ne v$ and each $w\in\{v_{X_2},v_{X_3}\}$ with $\Jac(f,g,w)\ne0$, put
$D=m+n+\mu(w)-3$. Then
\[
 (U-1)(\Ncal\cap V_D)\ne0,\qquad
 \mu(w)\ge2d-2m-n+4 .
\]
\end{prop}
\begin{proof}
The invariant $f$ cannot be a coordinate by Lemma~\ref{lem:fixcoord}.
In particular $m\ne1$. If $m=2$, then $f=X_1+(L+c)^2$ for a linear
form $L$. If $X_1,L$ are independent, complete them to linear coordinates.
Replacing $X_1$ by $f$ still gives coordinates. Otherwise $L=aX_1$,
and $\sigma f=f$ implies $z+a^2z^2=0$ for $z=\sigma X_1-X_1$. Thus
$z$ is constant and $\mu(X_1)=1$, again impossible. Since $m>1$ is
even by Lemma~\ref{first}, we get $m\ge4$.
Lemma~\ref{lem:gapfix} and Proposition~\ref{bridge} give $n\ge2m$
and the upper bound on $d$.
If $d>D_0$, the lower bound follows from $m\ge2$. Otherwise Lemma~\ref{mixed} with $S=\sigma$ gives
$v_{X_2X_3}\ne0$ and a triple $f,g,w$ fixed by $U$. Since $w\notin K[f]$,
$n\le\mu(w)\le d-1$.
The bounded trace for $\langle U\rangle$ now makes $(U-1)^3$ nonzero
on $V_D$. If $U$ fixed $\Ncal\cap V_D$ pointwise, Lemma~\ref{nil} would kill this
third power. By \eqref{extract}, such fixation would follow from
$D+m-1<2d$. Hence $2d\le D+m-1=2m+n+\mu(w)-4$, as asserted.
\end{proof}

\begin{cor}[A further restriction in the small-degree case]\label{cor:smallgap}
Under the hypotheses of Proposition~\ref{prop:order8test}, suppose
$d\le D_0$, and take $v$ as there. Put $\theta=\sigma^4$,
$I=\mathfrak a_\theta$, and let $I^{[2]}$ be the ideal generated by the
squares of elements of $I$. Then $q=v_{X_2X_3}=Q(f)$ with $0\ne Q\in K[T^2]$, and
\[
 q\,I\subseteq I^{[2]} .
\]
In particular $q$ is integral over $I$, and $q$ vanishes on the fixed
locus of $\theta$. For a fixed point $P$ of $\theta$ let $r_P(\theta)$ be
the least order of vanishing at $P$ of a nonzero coordinate increment of
$\theta$, minus one. If $P_1,\ldots,P_t$ are fixed points of $\theta$ at
which $f$ takes distinct values, then
\[
 d\ge m\sum_{i=1}^t\bigl(r_{P_i}(\theta)+1\bigr)+2 .
\]
If $\sigma$ fixes $P$ and $r=r_P(\sigma)$ is defined in the same way, then
$n\ge r_P(\theta)\,m+4\ge9rm+4$.
\end{cor}
\begin{proof}
Lemma~\ref{mixed} with $S=\sigma$ gives $q\ne0$.
By Lemma~\ref{low}, $q=Q(f)$.
Write $v_i=\partial_{X_i}v$. By Lemma~\ref{lem:minmove}(a),
$Uv=v+c^2$ with $Uc=c$ and $c\ne0$, so $\theta v=v$.
To see that $Q'=0$, put $y=qv-v_2v_3$. Its two transverse derivatives
vanish and $\mu(y)\le2d-2$. Thus $\partial_{X_1}y$ is a square with
root of orbit degree below $d$, so it is fixed by $U$. Since $U$ fixes
$q,v_2,v_3$, differentiation of $(U-1)y=qc^2$ gives $Q'(f)c^2=0$.
This proves the assertion about $Q$. The common kernel
$\Ncal=A^2[f]$ satisfies $(\theta-1)\Ncal\subseteq I^{[2]}$, because
$\theta f=f$ and $(\theta-1)(c^2)=((\theta-1)c)^2$. The polynomials
$v_{X_2}-qX_3$ and $v_{X_3}-qX_2$ lie in $\Ncal$, and $\theta$ fixes $v_{X_2},v_{X_3},q$. Hence
$q(\theta X_3-X_3)$ and $q(\theta X_2-X_2)$ lie in $I^{[2]}$. Moreover
$X_1-f\in A^2$, so $\theta X_1-X_1\in I^{[2]}$. This proves the inclusion.

Since $I^{[2]}\subseteq I^2$, write $q$ times a column of generators
of $I$ as a matrix with entries in $I$ times that column. Its characteristic
polynomial evaluated at $q$ annihilates $I\ne0$ and hence vanishes in
the domain $A$. This proves
integrality, and hence $q\in\sqrt I$. At a fixed point $P$ of $\theta$
one has $\operatorname{ord}_PI=r_P(\theta)+1$ and
$\operatorname{ord}_PI^{[2]}\ge2\operatorname{ord}_PI$, so
$\operatorname{ord}_Pq\ge r_P(\theta)+1$. As $\dd f=\dd X_1$, this order is
the multiplicity of $f(P)$ as a root of $Q$. Summing over distinct
values gives $m\sum_i(r_{P_i}(\theta)+1)\le m\deg Q=\mu(q)\le d-2$.
For one point, $d\le m+n-2$ gives $n\ge r_P(\theta)m+4$, and
$r_P(\theta)\ge9r$ by Proposition~\ref{prop:JI-rank-jump}.
\end{proof}

An element of order $16$ in $\JI_3$ would have no geometric fixed
point. For $n>3m/2$ it would also have $\epsilon\ne0$. Indeed,
if $\epsilon=0$ then $\sigma^2$ fixes $B$ and
Lemma~\ref{lem:twobounds} applies with $S=\sigma$.
Fixed points of its powers would still have to be considered
separately (Example~\ref{ex:partialfree}).

\begin{que}\label{que:p2}
Let $p=2$. Does every element of $2$-power order in $\CJ_3(K)$
have order dividing $8$? In $\JI_3(K)$, does the order divide $4$
in the presence of a geometric fixed point?
\end{que}
Both proposed bounds are attained in Example~\ref{exa:sharp}.

\subsection{Finite subgroups}\label{sec:subgroups}
We return to an arbitrary field $K$ of characteristic $p>0$.
\begin{cor}[Finite subgroups]\label{cor:subgroups}
Let $H$ be a finite subgroup of $\CJ_3(K)$ and put $P=H\cap\JI_3(K)$.
\begin{enumerate}
\item $P$ is a normal $p$-subgroup of $H$, and $F\mapsto J_F$ induces an
embedding of $H/P$ into $\GL_3(K)$. In particular, every subgroup of $H$ of
order prime to $p$ embeds into $\GL_3(K)$.
\item Every $p$-subgroup $S$ of $H$ has exponent dividing $p^3$ for
odd $p$ and $16$ for $p=2$.
\item Suppose $S$ has a common geometric fixed point. Its exponent
divides $p^2$ if $p$ is odd, and divides $8$ if $p=2$ and $S\le P$.
\end{enumerate}
\end{cor}

\begin{proof}
By Lemma~\ref{lem:CJ}(c) the map $F\mapsto J_F$ is a homomorphism on
$\CJ_3(K)$ with kernel $\JI_3(K)$. Hence $P$ is normal in $H$ and $H/P$ embeds
into $\GL_3(K)$. Every element of $P$ has $p$-power order by
Lemma~\ref{lem:primetop}, so $P$ is a $p$-group by Cauchy's theorem. A subgroup
of $H$ of order prime to $p$ meets $P$ trivially. This proves (1). The orders of the
elements of $S$ divide the respective bounds of Theorem~\ref{main}.
Taking their least common multiple proves (2) and (3).
\end{proof}
\noindent The same argument with Lemma~\ref{lem:primetop} shows that every
finite subgroup of $\JI_n(K)$ is a $p$-group, for every $n$.

\begin{exa}[Finite subgroups of unbounded rank]\label{exa:rank}
For $N\ge1$ put
\[
 H_N=\Bigl\{\Bigl(X_1+\sum_{j=1}^Na_jX_2^{pj},\ X_2,\ X_3\Bigr):
 a_1,\ldots,a_N\in\F_p\Bigr\}\le\JI_3(K).
\]
Composition adds the coefficients $a_j$, so $H_N$ is elementary abelian of
order $p^N$. Every element of $H_N$ fixes all points of the plane $X_2=0$.
Thus the exponents of the finite subgroups of $\JI_3(K)$ are bounded, whereas
their orders and the ranks of their elementary abelian subgroups are not, even
for subgroups with a common fixed point.
\end{exa}

\section{Local and global degree bounds}\label{sec:local}
The order of a cyclic group imposes restrictions on the degrees of
its elements. We first estimate the degree of the last nonidentity
$p$-power at a fixed point. We then ask how small the degree of a
generator of order $p^3$ can be.

\subsection{The rank at a fixed point}\label{sec:rank}
For $F\ne\id$ fixing the origin with $J_F(0)=I_n$, write $F=X+H$.
As in Proposition~\ref{bridge}, the local rank $r(F)$ is the least
order of vanishing of a nonzero $H_i$ at the origin, minus one.
We set $\operatorname{ord}_0(0)=+\infty$.

\begin{prop}[Frobenius rank jump]\label{prop:JI-rank-jump}
Let $F\in\JI_n(K)$ fix the origin, $F\ne\id$, and put $d=r(F)+1$ and
$M=p(p-1)$. Then $p\mid d$. If $F^{(p)}\ne\id$, then
\[
 r(F^{(p)})+1\ge M(d-1)+\max\{d,M\},\qquad r(F^{(p)})\equiv-1\pmod p .
\]
For $n\ge3$ every value allowed by these conditions occurs. For every positive
multiple $d$ of $p$ and every integer $b\ge\max\{0,(d-M)/p\}$ the element
\[
 F_{d,b}=\bigl(X_1,\ X_2+X_1^d,\ X_3+X_1^{pb}X_2^M,\ X_4,\ldots,X_n\bigr)\in\JI_n(\F_p)
\]
has order $p^2$, $r(F_{d,b})=d-1$ and $r(F_{d,b}^{(p)})=dM+pb-1$. Consequently, if
$|F|=p^e$ with $e\ge1$, then $\deg F^{(p^{e-1})}\ge 1+(p-1)(p^2-p+1)^{e-1}$.
\end{prop}
\begin{proof}
By Lemma~\ref{lem:CJ}(b) every $H_i$ lies in $A_0=K[X_1^p,\dots,X_n^p]$, so its
order of vanishing is divisible by $p$. Write $\Delta=\Delta_F$ and
$\operatorname{ord}=\operatorname{ord}_0$. As $\sigma$ is a ring endomorphism,
$\Delta(uv)=\Delta u\cdot v+u\cdot\Delta v+\Delta u\cdot\Delta v$ and
$\Delta^s(u^p)=(\Delta^su)^p$. By induction $\Delta^s(u_1\cdots u_a)$ is a sum of
integer multiples of products $\prod_j\Delta^{s_j}u_j$ with $\sum_js_j\ge s$. On
the generators $X_i^p$ of $A_0$ the increment is $H_i^p$, of order of vanishing at least
$pd$, so $\Delta$ raises the order of vanishing of elements of $A_0$ by at least $p(d-1)$.
Since $\Delta X_i=H_i\in A_0$, one gets $\operatorname{ord}\Delta^sX_i\ge
d+(s-1)p(d-1)$ and $\operatorname{ord}\Delta^s(X_i^p)\ge pd+(s-1)p^2(d-1)$ for
$s\ge1$.

By Lemma~\ref{lem:PF}, $(F^{(p)})_i-X_i=\Delta^{p}(X_i)=\Delta^{p-1}(H_i)$. Let
$N=X^{p\alpha}$ be a monomial of $H_i$ and $a=|\alpha|$, so $pa\ge d$. If
$a\ge p-1$, then $\operatorname{ord}\Delta^{p-1}N\ge pa+M(d-1)\ge
\max\{d,M\}+M(d-1)$. Let $a<p-1$, so that $d\le pa<M$, and write $N=u_1\cdots u_a$
with $u_j=X_{i_j}^p$. A product in which exactly $c\ge1$ factors carry a
positive power of $\Delta$ has order at least
$p(a-c)+pdc+p^2(d-1)(p-1-c)$. This decreases in $c$, and $c\le a$, so it is at
least
\[
 pda+p^2(d-1)(p-1-a)=Md+p(p-1-a)\bigl((p-1)d-p\bigr)\ge Md,
\]
as $d\ge p$. In both cases the order is at least $M(d-1)+\max\{d,M\}$. The
congruence holds because $F^{(p)}\in\JI_n(K)$ again has increments in $A_0$.

The increments of $F_{d,b}$ are $X_1^d$ and $X_1^{pb}X_2^M$, with orders of vanishing $d$ and
$pb+M\ge d$, and they lie in $A_0$. Lemma~\ref{lem:extension} with
$u=X_1^{pb}$, $v=X_2$ and $e=X_1^d$ gives
$F_{d,b}^{(p)}=(X_1,X_2,X_3-X_1^{pb+dM},X_4,\ldots,X_n)$, of order $p$. As
$M(d-1)+\max\{d,M\}=dM+p\max\{0,(d-M)/p\}$, every multiple of $p$ allowed by the
inequality equals $dM+pb$ for an admissible $b$. Finally, the inequality gives
$r(F^{(p)})\ge(p^2-p+1)r(F)$ and $r(F)\ge p-1$. Every nonidentity power of $F$ fixes
the origin and lies in $\JI_n(K)$. Iterating and using $\deg G\ge r(G)+1$ gives
the last assertion.
\end{proof}

At $p=2$ the local estimate gives degree at least $28$ for the last
nonidentity power of a hypothetical element of order $16$ with a fixed
point. The global argument in Theorem~\ref{main}(2) excludes such an
element. A fixed point alone does not ensure finite order. For example,
$(X_1+(X_2+X_1^p)^p,X_2+X_1^p,X_3)$ is a product of two elementary
automorphisms in $\JI_3$. Its first two components after $j\ge1$
iterations have degrees $p^{2j}$ and $p^{2j-1}$, by induction.

\subsection{A degree bound from quadratic displacement}
We now use the special form of a polynomial with identity Jacobian
matrix. Below degree $3p$ its displacement is at most quadratic in
the $p$th powers of the variables. Taking a symmetric difference
turns the injectivity condition into a family of semilinear equations.

\begin{prop}[Quadratic displacement]\label{prop:quadratic}
Let $p>2$, $q=p^e$ with $e\ge1$, and let $F=X+H(X^{[q]})$, where $X^{[q]}=(X_1^q,\ldots,X_n^q)$ and
$H\in K[t_1,\ldots,t_n]^n$ has degree at most $2$. If $F$ is injective on
$\kb$-points, there is $P\in\GL_n(K)$ such that $P^{-1}\circ F\circ P$ is
unitriangular. In particular $F\in\TA(K,n)$ and $F^{(p^n)}=\id$, and
$F^{(p^{n-1})}=\id$ if $F$ has a fixed point over $\kb$. For $q=p$ this applies to every element of $\JI_n(K)$
of degree less than $3p$.
\end{prop}
\begin{proof}
Write $H(t)=c+Lt+Q(t)$ with $Q$ quadratic and $C(t)=J_H(t)=C_0+\sum_jt_jC_j$.
Since $q$ is odd and $Q(u+v)-Q(u-v)=2J_Q(u)v$,
\[
 \tfrac12\bigl(F(a+b)-F(a-b)\bigr)=b+C(a^{[q]})b^{[q]} .
\]
By injectivity, for every $t\in\kb^n$ the additive map
$\ell_t(b)=b+C(t)b^{[q]}$ has trivial kernel on $\kb^n$. The $q$-semilinear map
$S_t(v)=C(t)v^{[q]}$ is nilpotent. Otherwise the images of its powers stabilize
at a subspace $W\ne0$ on which $S_t$ is bijective. In a basis of $W$ the
equation $v+S_t(v)=0$ reads $a^{[q]}=Ea$ with $E$ invertible. The polynomials
$Y_i^q-\sum_jE_{ij}Y_j$ have pairwise coprime leading monomials $Y_i^q$ in a graded order and hence form a Gr\"obner basis, so the quotient algebra has
dimension $q^{\dim W}$, and their Jacobian matrix $-E$ is invertible. Hence they
have $q^{\dim W}$ distinct zeros in $\kb^{\dim W}$, among them a nonzero one,
which lies in the kernel of $\ell_t$.
The kernels of the powers of $S_t$ are $\kb$-subspaces that strictly increase until
they stabilize. Hence $S_t^n=0$, so
$C(t)C(t)^{[q]}\cdots C(t)^{[q^{n-1}]}=0$ identically in $t$
because $\kb$ is infinite. On expanding this identity, a
word $(i_0,\ldots,i_{n-1})\in\{0,\ldots,n\}^n$ contributes the monomial
$\prod_{r:\,i_r>0}t_{i_r}^{q^r}$, and distinct words give distinct
monomials (read the base-$q$ digits). Hence every product of $n$ of the
semilinear maps $S_i(v)=C_iv^{[q]}$ vanishes. These identities hold
over $K$. Choose a nonzero vector $w\in K^n$ in the image of a longest
nonzero product on $K^n$, allowing the empty product. All $S_i$ kill $Kw$.
Induction on $K^n/Kw$ gives a flag over $K$, with basis matrix $P$,
such that every $P^{-1}C_iP^{[q]}$ is strictly upper triangular. Then
$H'(t)=P^{-1}H(P^{[q]}t)$ has strictly upper triangular Jacobian matrix, and
since $\deg H'\le2<p$ its $i$th component depends only on
$t_{i+1},\ldots,t_n$. Thus $P^{-1}\circ F\circ P$ has components
$X_i+H'_i(X_{i+1}^q,\ldots,X_n^q)$, with $H'_n\in K$. Every such map satisfies
$F^{(p^n)}=\id$, by induction from the last coordinate. A fixed point over $\kb$
forces $H'_n=0$, and then the induction starts in $n-1$ variables over
$K[X_n]$, which gives $F^{(p^{n-1})}=\id$. The usual strong nilpotence
criterion \cite{dB13,EH96} concerns
products of Jacobian matrices at independent points. Here the products are
twisted by Frobenius, and the passage from nilpotence of each $S_t$ to the
vanishing of all words uses the uniqueness of base-$q$ digits.
\end{proof}
The order in Proposition~\ref{prop:quadratic} can be bounded more precisely by
the Pascal depth. For $F$ of finite $p$-power order put $\Delta=\Delta_F$. For
$u\in A_n$ let
$\tau(u)=\tau_K^F(u)=\min\{j\ge1:\Delta_F^ju=0\}$ for $u\ne0$, and
$\tau(F)=\tau_K(F)=\max_i\tau(X_i)$. By Lemma~\ref{lem:PF},
$F^{(p^s)}=\id$ if and only if $p^s\ge\tau(F)$, so $|F|=p^{\lceil\log_p\tau(F)\rceil}$.

\begin{lem}[Pascal depth]\label{lem:depth}
For nonzero $u,v$ one has $\tau(u+v)\le\max\{\tau(u),\tau(v)\}$ when $u+v\ne0$,
$\tau(uv)\le\tau(u)+\tau(v)-1$, and $\tau(u^q)=\tau(u)$ for every power $q$ of $p$.
\end{lem}
\begin{proof}
The first assertion is clear. The discrete Leibniz rule
$\Delta^r(uv)=\sum_j\binom rj\Delta^ju\cdot\sigma^j\Delta^{r-j}v$ gives the second, and
$\Delta^j(u^q)=(\Delta^ju)^q$ gives the third.
\end{proof}

\begin{cor}[Low degree]\label{cor:lowdeg}
In Proposition~\ref{prop:quadratic}, the order of $F$ divides
$p^{\lceil\log_p2^n\rceil}$, and $p^{\lceil\log_p2^{n-1}\rceil}$ if $F$ has a fixed
point over $\kb$. In particular, for $p>2$ and
$F\in\JI_3(K)$ with $\deg F<3p$, the order of $F$ divides $9$, $25$, $49$ or $p$
according as $p=3$, $5$, $7$ or $p\ge11$, and $F^{(p)}=\id$ if $p\ge5$ and $F$ has a
fixed point over $\kb$. These three-dimensional bounds are attained. Consequently an element of
$\JI_3(K)$ of order $p^3$, $p>2$, has degree at least $3p$.
\end{cor}
\begin{proof}
The order is invariant under conjugation, so we may replace $F$ by the
unitriangular map $P^{-1}\circ F\circ P$ of the proof of
Proposition~\ref{prop:quadratic}. There $\Delta X_n=H'_n\in K$,
so $\tau(X_n)\le2$, and $\tau(X_n)=1$ in the presence of a fixed point. For
$i<n$, $\Delta X_i=H'_i(X_{i+1}^q,\ldots,X_n^q)$ with $\deg H'_i\le2$.
If this increment is zero, then $\tau(X_i)=1$. Otherwise
Lemma~\ref{lem:depth} gives $\tau(X_i)\le1+\bigl(2\max_{j>i}\tau(X_j)-1\bigr)=
2\max_{j>i}\tau(X_j)$. Induction gives $\tau(F)\le2^n$, and $\tau(F)\le2^{n-1}$
with a fixed point. In applying this estimate we compute the depth in
the new coordinates, where the order is unchanged. For $n=3$ the depth
is at most eight, or four with a fixed point.
The map $(X_1+1,X_2+X_1^{2p},X_3+X_2^{2p})$ has order $9$, $25$, $49$ for
$p=3,5,7$, respectively. Indeed $\sigma^3 X_2=X_2-1$ for $p=3$. For $p=5,7$
the orbit of the origin consists of the points $(a_j,b_j,c_j)$ with $a_j=j$ and
$b_j=\sum_{i<j}i^2=j(j-1)(2j-1)/6$ in $\F_p$.
Thus $c_p=\sum_{j=0}^{p-1}b_j^2$ equals $2$ modulo $5$ and $3$
modulo $7$. In particular $F^{(p)}\ne\id$ in both cases. The map
$(X_1,\,X_2+X_1^3,\,X_3+X_2^6)$ of Example~\ref{exa:sharp} has order $9$ and a fixed point,
and $(X_1,\,X_2+X_1^p,\,X_3)$ has order $p$ and a fixed point.
The last assertion follows since every element of $\JI_3(K)$ of degree below
$3p$ satisfies the hypotheses of Proposition~\ref{prop:quadratic}.
\end{proof}

For triangular automorphisms the bound on the degree can be improved, and
the improved bound is sharp in every characteristic.

\begin{prop}[Degree of triangular elements of order $p^3$]\label{prop:tridegree}
Let $p$ be any prime and let $F\in\JI_3(K)$ be a triangular automorphism of
order $p^3$. Then $\deg F\ge2p(p-1)$. The element $W$ of
Example~\ref{exa:sharp} attains this bound.
\end{prop}
\begin{proof}
After a permutation of the variables, Lemma~\ref{lem:CJ}(b) gives
\[
 F=\bigl(X_1+a,\ X_2+P(X_1^p),\ X_3+Q(X_1^p,X_2^p)\bigr)
\]
with $a\in K$, $P\in K[T_1]$ and $Q\in K[T_1,T_2]$. Let $S$ be the restriction
of $\sigma$ to $K[X_1,X_2]$. By Lemma~\ref{lem:extension}(1), applied to $X_1$,
$X_2$ and $X_3$ in turn, each variable contributes at most one factor of $p$ to the
order of $F$. Since $|F|=p^3$, we get $a\ne0$, $|S|=p^2$ and $\Tr_S(Q(X_1^p,X_2^p))\ne0$.
Moreover $\sigma^pX_2=X_2+c$, where $0\ne c\in K[X_1]$ is invariant under
$X_1\mapsto X_1+a$.

Suppose $\deg F<2p(p-1)$. Each monomial in $Q(X_1^p,X_2^p)$
has the form $X_1^{pi}X_2^{pk}$ with $i+k<2(p-1)$. Factor the
trace through $\langle S^p\rangle$. By \eqref{eq:shortsum},
\[
 \Tr_{\langle S^p\rangle}(X_1^{pi}X_2^{pk})
 =X_1^{pi}\left(\sum_{l\in\F_p}(X_2+lc)^k\right)^p
 =\begin{cases}-X_1^{pi}c^{p(p-1)}& k=p-1,\\0& k\ne p-1.\end{cases}
\]
In the only surviving case $i<p-1$. Since $Sc=c$, the remaining sum
is $-c^{p(p-1)}\sum_{j\in\F_p}(X_1+ja)^{pi}=0$ by the same formula.
Thus $\Tr_S(Q(X_1^p,X_2^p))=0$, a contradiction. The degree of $W$ is
$2p(p-1)$.
\end{proof}
\noindent Conjugation by an invertible linear map preserves the degree and the
group $\JI_3(K)$. Therefore the bound also holds for elements of order $p^3$ of
$\JI_3(K)$ that are triangular in some linear coordinates. For odd $p$ this improves the general bound $3p$ of
Corollary~\ref{cor:lowdeg}. For these primes we do not know whether
$\JI_3(K)$ contains an element of order $p^3$ and degree below $2p(p-1)$.

\section{Cyclic groups of order \texorpdfstring{$p^3$}{p cubed}}\label{sec:extremal}
At order $p^3$ two questions remain. How much of the action is
already visible on the first two minima? Can these polynomials be
used as the first two coordinates of a triangular action? We address
the first question for odd $p$. The elements $F_r$ of
Proposition~\ref{prop:nontri} show that the answer to the second is
negative in general. We then compare conjugacy on the orbit strata and on affine space for
an explicit family, in every characteristic $p>0$.

\subsection{The second minimum}\label{sec:gap-ext}
At order $p^3$ the restriction to $B$ has the largest order possible
for a unitriangular action in two variables. The only possible exception
left by Proposition~\ref{oddstep} is in characteristic three. We exclude
it in Appendix~\ref{third} by examining the last step of the derivative
filtration.

\begin{prop}\label{prop:exc}
Suppose $p=3$ and $F\in\CJ_3(K)$ has order $27$, and let $g$ be as in
Lemma~\ref{first}. Then $\sigma^3g\ne g$.
\end{prop}

\begin{prop}[The second minimum at extremal order]\label{prop:extgap}
Let $p>2$ and let $F\in\CJ_3(K)$ have order $p^3$. Let
$f,g,m,n,\epsilon$ and $B$ be as in Lemma~\ref{first} and put $U=\sigma^p$.
Then $\epsilon\ne0$, $Ug\ne g$, and the restriction of $\sigma$ to $B$
has order $p^2$. Moreover,
\[
 n\ge
 \begin{cases}
 4m &\text{if }p=3\text{ and }(J_F-I_3)^2\ne0,\\
 p(p-1)m &\text{otherwise.}
 \end{cases}
\]
\end{prop}
The proof of the estimate is given in Appendix~\ref{third}. The
nonvanishing assertion controls the entire space $V_n$. Indeed,
\[
 V_n\cap A^U=V_n\cap K[f].
\]
Otherwise the quotient of the left side by the right side would contain
a nonzero class fixed by $\sigma$, giving an admissible second minimum
fixed by $U$. Also, for every $v\in V_n$ the derivatives of $v$ lie in
$K[f]$, so $(U-1)v=c^p$ with $\mu(c)\le n/p<n$. Thus $c\in K[f]$ and
$U-1$ induces an injection
\[
 V_n/(V_n\cap K[f])\ \longrightarrow\ V_n\cap K[f]^p .
\]
\begin{exa}[Attainment of the gap]\label{ex:gapattain}
For the map $W$ of Example~\ref{exa:sharp},
choose $f=X_1$, so $m=1$. The second minimum is at most $p(p-1)$ by
testing $X_2$. Proposition~\ref{prop:extgap} gives equality since $J_W=I_3$.
\end{exa}

\begin{exa}[The bound $n\ge4m$ is attained]\label{ex:fourm}
Let $p=3$, $g=X_2+X_1^3X_3$ and
\[
 F=\bigl(X_1+1,\ X_2-X_3-(X_1+1)^3X_1^6g^6,\ X_3+X_1+X_1^6g^6\bigr).
\]
All exponents in $(X_1+1)^3X_1^6g^6$ and $X_1^6g^6$ are divisible by $3$, so
\[
 J_F=\begin{pmatrix}1&0&0\\0&1&-1\\1&0&1\end{pmatrix},\qquad
 (J_F-I_3)^2\ne0,\qquad (J_F-I_3)^3=0 .
\]
One computes $\sigma g=g+X_1^4+X_1$, so that in the coordinates $X_1,g,X_3$, with
$X_2=g-X_1^3X_3$,
\[
 F=\bigl(X_1+1,\ g+X_1^4+X_1,\ X_3+X_1+X_1^6g^6\bigr).
\]
For $j=0,1,2$ the translates of $X_1$ are $X_1+j$, and
$\sum_{j\in\F_3}((X_1+j)^4+X_1+j)=-1$. Thus $\sigma^3g=g-1$.
By Lemma~\ref{lem:extension}(2) with $u=X_1^6$, $v=g$ and $e=-1$, the trace of
the increment $X_1+X_1^6g^6$ of $X_3$ over the nine translates is
$-\sum_{j\in\F_3}(X_1+j)^6=1$. Thus $|F|=27$.
Here $m=1$ and $\mu(g)=4$, so Proposition~\ref{prop:extgap} gives
$n=4m=4$. Thus $n\ge6m$ can fail when $(J_F-I_3)^2\ne0$.
\end{exa}

\begin{prop}[Attaining $n=4m$ for every admissible first minimum]\label{prop:fourmQ}
Let $p=3$, let $Q>0$ be divisible by $3$, $t=X_1-X_3^Q$, $g=X_2+t^3X_3$ and
$B_Q=(t^3-t)^{3Q^2}$. Let $F$ be the automorphism given in the coordinates $t,g,X_3$
by
\[
 \sigma t=t+1,\qquad \sigma g=g+t^4+t,\qquad \sigma X_3=X_3+t+B_Qt^6g^6 .
\]
Then $F\in\CJ_3(K)$, $J_F$ is the matrix of Example~\ref{ex:fourm}, $|F|=27$,
$m=Q$ and $n=4Q$. Together with Example~\ref{ex:fourm} and
Corollary~\ref{cor:firstmin}, this shows that $n=4m$ is attained
for every admissible first minimum.
\end{prop}
\begin{proof}
As $X_1=t+X_3^Q$ and $X_2=g-t^3X_3$, the polynomials $t,g,X_3$ are coordinates. In the
original coordinates $\sigma X_1=t+1+(\sigma X_3)^Q$,
$\sigma X_2=X_2-X_3-(t+1)^3B_Qt^6g^6$ and $\sigma X_3=X_3+X_1-X_3^Q+B_Qt^6g^6$. As $3\mid Q$ and
$B_Qt^6g^6$ is a cube, $J_F$ is the matrix of Example~\ref{ex:fourm}. As in
Example~\ref{ex:fourm} we get $\sigma^3g=g-1$, and Lemma~\ref{lem:extension}(2)
with $u=B_Qt^6$, $v=g$ and $e=-1$ gives $\sigma^9X_3=X_3+B_Q$. Thus $\sigma^9=(t,g,X_3+B_Q)$ in the coordinates
$t,g,X_3$, and $|F|=27$.

As $\sigma^jt=t+j$, one has $\mu(t)=Q$. As $\deg g=3Q+1$ and
$\sigma g-g=t^4+t$ has degree $4Q$, one has $\mu(g)=4Q$. Let $u\notin K$ with
$\deg u<Q$. A polynomial of degree $D$ in $X_1,X_2,X_3$ has degree at most
$D\max\{Q,4\}$ in $t,g,X_3$, and $(Q-1)\max\{Q,4\}<9Q^2=\deg_t B_Q$. If
$u\notin K[t,g]$, the test of Example~\ref{ex:explicitmin}, applied in the
variables $t,g,X_3$ to $\sigma^9$ and $X_3$, shows that $\sigma^9u$ has degree at
least $9Q^2$ in $t,g,X_3$, hence degree at least $9Q^2/\max\{Q,4\}\ge Q$. If
$u=\sum c_{ab}t^ag^b$, then $\deg_{X_2}u=\max\{b:c_{ab}\ne0\}<Q$, and the leading term
of $t^ag^b$ in $X_3$ is a nonzero multiple of $X_3^{Qa+(3Q+1)b}$. These exponents
are pairwise distinct for $b<Q$, so $\deg u\ge Q$. Hence $m=Q$.

Proposition~\ref{prop:extgap} now gives $n\ge4Q$ and the test
polynomial $g$ gives the reverse inequality.
\end{proof}

\begin{exa}[Jordan types at extremal order]\label{ex:jordan}
Let $p>2$, $M=p(p-1)$, $\alpha,\beta\in K$, $N\ge1$, $B=(X_1^p-X_1)^{pN}$ and
\[
 F_{\alpha,\beta}=\bigl(X_1+1,\ X_2+\alpha X_1+X_1^M,\ X_3+\beta X_2+BX_1^MX_2^M\bigr)\in\CJ_3(K).
\]
The Jordan type of $J_{F_{\alpha,\beta}}$ is $(1,1,1)$, $(2,1)$, $(2,1)$, $(3)$ for
$(\alpha,\beta)=(0,0),(1,0),(0,1),(1,1)$. As $p$ is odd,
$\sum_{i\in\F_p}\bigl(\alpha(X_1+i)+(X_1+i)^M\bigr)=-1$, so $\sigma^pX_2=X_2-1$. By
Lemma~\ref{lem:extension}(2) with $u=BX_1^M$, $v=X_2$ and $e=-1$, the trace of
$\beta X_2$ over the $p^2$ translates is zero and that of $BX_1^MX_2^M$ is
$-B\sum_{i\in\F_p}(X_1+i)^M=B$, so
$F_{\alpha,\beta}^{(p^2)}=(X_1,X_2,X_3+B)$ and $|F_{\alpha,\beta}|=p^3$. Moreover $m=1$ and $n=M$.
Indeed $\mu(X_2)=M$. Let $u\notin K[X_1]$ with $\deg u<M$. The test of
Example~\ref{ex:explicitmin}, applied to $\sigma^{p^2}$ and $X_3$ over $K[X_1,X_2]$, with
$\deg B\ge p^2>M$, shows $\mu(u)\ge M$ unless $u\in K[X_1,X_2]$. For $u\in K[X_1,X_2]$ it
applies to $\sigma$ and $X_2$, since $X_1\mapsto X_1+1$ does not change the degrees of
the coefficients, and again $\mu(u)\ge M$. For $p=3$ and $\alpha\beta\ne0$ this gives
$n=6m$, whereas Example~\ref{ex:fourm} has $n=4m$ and the same Jordan type. Thus
at $p=3$ the Jordan type of $J_F$ does not determine $n/m$.
\end{exa}

\subsection{Large first minimum}

\begin{prop}[Extremal elements with large first minimum]\label{prop:FQ}
Let $p>2$, $M=p(p-1)$, let $W$ be the map of Example~\ref{exa:sharp}, let $Q>0$ be divisible by
$p$, $H_Q=(X_1+X_3^Q,X_2,X_3)$ and $\widetilde F_Q=H_Q\circ W\circ H_Q^{-1}$. Then
$\widetilde F_Q\in\JI_3(K)$ has order $p^3$, and its first two minima are
$m=Q$ and $n=MQ=p(p-1)Q$.
\end{prop}
\begin{proof}
As $p\mid Q$, $H_Q\in\JI_3(K)$, which gives the first assertions. Put
$t=X_1-X_3^Q$. Then
\[
 \widetilde F_Q=\bigl(t+1+(X_3+t^MX_2^M)^Q,\ X_2+t^M,\ X_3+t^MX_2^M\bigr),\qquad t\circ \widetilde F_Q=t+1,
\]
so $\mu(t)=Q$. The leading forms of the components are, up to nonzero
scalars, $X_2^{MQ}X_3^{MQ^2}$, $X_3^{MQ}$ and $X_2^MX_3^{MQ}$. Every $u\in A$ has a
unique expansion in the monomials $t^aX_1^bX_2^cX_3^j$ with $0\le j<Q$, whose
leading forms $X_1^bX_2^cX_3^{Qa+j}$ are pairwise distinct. If $\deg u<MQ$,
all exponents $a$ occurring satisfy $a<M$. After substitution of $\widetilde F_Q$
the leading form of $t^aX_1^bX_2^cX_3^j$ is, up to a scalar,
$X_2^{M(Qb+j)}X_3^{Q(a+M(Qb+c+j))}$. These monomials are pairwise distinct,
since $Qb+j$ determines $b,j$ and then $a+Mc$ determines $a,c$. If one of
$b,c,j$ is positive, the degree is at least $MQ$. Hence $\mu(u)<MQ$ implies
$u\in K[t]$. Finally $X_2\circ \widetilde F_Q^{(i)}=X_2+\sum_{j<i}(t+j)^M$, so $\mu(X_2)=MQ$, and we get $m=Q$ and $n=MQ$.
\end{proof}

\begin{cor}[First minima]\label{cor:firstmin}
For every $F\in\CJ_3(K)$ of $p$-power order, $m=1$ or $p\mid m$. For
$p>2$, every value in $\{1\}\cup p\Z_{>0}$ is the first minimum of an
element of order $p^3$ of $\JI_3(K)$, with $n=p(p-1)m$.
\end{cor}
\begin{proof}
In Lemma~\ref{first}, $f=X_1+s^p$ and $\sigma f-f\in K$, so $m=\deg f$ is $1$
or $p\deg s$. The values are realized by $W$ and by
Proposition~\ref{prop:FQ}.
\end{proof}

\noindent The first minimum depends on the coordinates. The element $\widetilde F_Q$
acts on the coordinate $t=X_1-X_3^Q$ by translation. Thus even a
single conjugacy class can have arbitrarily large first minimum.
For conjugacy questions we turn to a property preserved by every
change of coordinates, the existence of fixed points of a given power.

\subsection{Fixed points of the generator and its powers}
The following example works over any field of positive characteristic.
\begin{exa}[The generator and its powers]\label{ex:partialfree}
For any prime put $M=p(p-1)$, $b=(X_1^p-X_1)^p$ and
\[
              F=(X_1+1,\ X_2+b X_1^M,\ X_3+b X_1^M X_2^M).
\]
The polynomial $b$ is fixed, $J_F=I_3$, and $F$ is triangular.
By \eqref{eq:powersum} we have $\sigma^p X_2=X_2-b$.
Lemma~\ref{lem:extension}(2) with $u=bX_1^M$, $v=X_2$ and $e=-b$ gives
\[
 \sigma^{p^2}X_3-X_3=
 -b^{M+1}\sum_{i\in\F_p}(X_1+i)^M=b^{M+1}.
\]
Thus $F$ has order $p^3$, $\mathfrak a_\sigma=A$ and
$\mathfrak a_{\sigma^{p^2}}=(b^{M+1})$.
\end{exa}
\begin{rem}[Fixed points and freeness]
The generator has no fixed point. Its last nonidentity power has
fixed points, whereas that of $W$ is a nontrivial translation. Hence
the two automorphisms are not conjugate in $\GA_3(K)$. On each plane $X_1=\alpha$ with
$\alpha\in\F_p$, its $p$th power fixes every point. Thus the absence
of a fixed point of the generator is strictly weaker than freeness of
the cyclic action, even at extremal order.
\end{rem}

\subsection{Nontriangularizable elements of order \texorpdfstring{$p^3$}{p cubed}}
We now work over an arbitrary field $K$ of characteristic $p>0$.
This includes $p=2$, where we make no assertion that $p^3$ is maximal.
We shall construct $F_r$ by prescribing a triangular action on
$X_1,q,X_3$ with
\[
 b=(X_1^p-X_1)^p,\qquad q=bX_2-X_3^p .
\]
The important distinction is between a coordinate over $K(X_1)$
and a coordinate over $K[X_1]$. To exploit it, we first isolate a
uniqueness property of plane actions. We use substitution operators throughout this argument.

\begin{lem}[A unique stable coordinate subalgebra]\label{lem:uniqtri}
Let $L$ be a field of characteristic $p>0$. For an element $U$ of order
$p^2$ in $\GA_2(L)$ there is exactly one $U$-stable subalgebra $L[q]$
of $L[X_2,X_3]$ with $q$ a coordinate.
\end{lem}
\begin{proof}
The group of substitutions is the amalgam of the affine group
$\mathcal A$ and the stabilizer $\mathcal B$ of $L[X_2]$ over their
intersection \cite{vdK,Nag72}. In its tree the vertices of type
$\mathcal B$ correspond to coordinate subalgebras, and $U$ fixes a
vertex \cite[I.4.3]{SerreTrees}.

At a fixed affine vertex choose coordinates in which $U$ is affine.
The adjacent vertices correspond to lines in the space of linear forms,
since $\mathcal A\cap\mathcal B$ stabilizes the line spanned by $X_2$
modulo constants. The linear part of $U$ is unipotent and cannot be the
identity, since a translation has order dividing $p$. It preserves
exactly one line. Thus a fixed vertex of type $\mathcal B$ exists.
Two such vertices would give a fixed affine vertex on the path between
them with two fixed neighbors, which is impossible.
\end{proof}

We will also need the invariants and transfer of a translation whose
step need not be a unit. For the invariant generator see
\cite[Lemma~2.1]{Kur22}.

\begin{lem}[Translations]\label{lem:transl}
Let $D$ be a domain of characteristic $p$ and let $\tau$ be the
$D$-automorphism of $D[v]$ given by $\tau v=v+c$, where $0\ne c\in D$.
For $R=D[v^p-c^{p-1}v]$ we have
\[
 D[v]^\tau=R,\qquad D[v]=\bigoplus_{j=0}^{p-1}Rv^j,\qquad
 \Tr_{\langle\tau\rangle}(D[v])=c^{p-1}R .
\]
\end{lem}
\begin{proof}
The generator of $R$ over $D$ is invariant and monic of degree $p$ in
$v$, which gives the basis. If $\sum_{i=0}^j r_iv^i$ with $r_i\in R$,
$r_j\ne0$ and $0<j<p$ were invariant, its difference would have
coefficient $jcr_j\ne0$ at $v^{j-1}$. The transfer is $R$-linear,
so \eqref{eq:shortsum} on the same basis gives its image.
\end{proof}

Put $M=p(p-1)$. Start with the first two steps of
Example~\ref{exa:sharp}, now in $X_1,q$. We want
$\sigma X_1=X_1+1$ and $\sigma q=q+X_1^M$.
Since $bX_2=q+X_3^p$, we need
$b\mid X_1^M+(\sigma X_3-X_3)^p$. Taking $X_3+q$ as the third
variable and giving it increment $b^rX_1^Mq^M$ does two things.
It makes $\sigma X_3-X_3\equiv-X_1^M\pmod b$, as required since
$b\mid X_1^M-X_1^{Mp}$, and it reproduces the last step of the
example up to the invariant factor $b^r$.

\begin{prop}[The subgroup of order $p^2$]\label{prop:nontri}
Let $b,q,M$ be as above. Put
$a=((X_1^{p-1}-X_1^M)/(X_1^p-X_1))^p$. For $r\ge1$ set
\[
 F_r=\bigl(X_1+1,\ X_2+a+b^{pr-1}X_1^{Mp}q^{Mp},\
            X_3-X_1^M+b^rX_1^Mq^M\bigr).
\]
Then $F_r\in\JI_3(K)$ has order $p^3$ and
\[
 F_r^{(p^2)}=(X_1,\,X_2+b^{pr-1},\,X_3+b^r).
\]
Neither $F_r^{(p)}$ nor $F_r$ is triangularizable over $\kb$.
The first two minima over $\kb$ are $m=1$ and $n=p^2+1$.
\end{prop}
\begin{proof}
Write $F=F_r$. To see that $a$ is a polynomial, evaluate the numerator
at every root of $X_1^p-X_1$. These roots are simple and the numerator
vanishes at each of them. All increments are $p$th powers, so $J_F=I_3$.
Since $ab=X_1^M-X_1^{Mp}$ and $b\circ F=b$, one gets $q\circ F=q+X_1^M$, the terms
$b^{pr}X_1^{Mp}q^{Mp}$ canceling. Put $z=X_3+q$. In the variables $X_1,q,z$ the action is
\[
 (X_1,q,z)\longmapsto(X_1+1,q+X_1^M,z+b^rX_1^Mq^M).
\]
On inverting $b$ these are coordinates, since $X_3=z-q$ and
$X_2=(q+X_3^p)/b$. Replacing $z$ by $z/b^r$ now gives exactly
$W$ of Example~\ref{exa:sharp}. Thus $\sigma^p q=q-1$ and
$\sigma^{p^2}X_3=X_3+b^r$. These polynomial identities hold in $A$
since $A\hookrightarrow A[1/b]$.
This gives the formula for $F^{(p^2)}$, which has order
$p$. Hence $F$ has order $p^3$ and is invertible.

\smallskip\noindent\emph{The obstruction to triangularity.}
It suffices to treat $U=\sigma^p$ since a power of a triangular
automorphism is triangular. We may extend $K$ to $\kb$.
Suppose that $U$ is triangular in coordinates $u,v,w$ and put
$B'=K[u,v]$. Its diagonal coefficients are $1$ since $|U|=p^2$.
The element $\theta=U^p$ fixes $u$, and its increments of $v$ and $w$ lie
in $K[u]$ and $K[u,v]$. Hence $\theta\ne\id$ has a nonzero coordinate
increment in $B'$, and every increment lies in
\[
 \mathfrak a_\theta=(b^{pr-1},b^r)=(b^r),
\]
since $pr-1\ge r$. Thus $b^r$ divides a nonzero element of $B'$ in
$A=B'[w]$. Taking degrees in $w$ gives $\deg_w b=0$, hence $X_1\in B'$.

Let $L$ be an algebraic closure of the field $K(X_1)$ and extend
scalars from $K[X_1]$ to $L$. We now have
\[
 L[X_2,X_3]=L[q,X_3]=B'_L[w],\qquad B'_L=L\otimes_{K[X_1]} B'.
\]
Here $U$ fixes $L$, preserves $B'_L$ and adds an element of $B'_L$
to $w$. Thus every translation $\delta_\lambda$ of $w$ by
$\lambda\in L$ fixing $B'_L$ commutes with $U$. By
Lemma~\ref{lem:uniqtri} it preserves $L[q]$, since $Uq=q-1$.
As $\delta_\lambda^p=1$, we have
$\delta_\lambda q=q+c(\lambda)$ for some $c(\lambda)\in L$.
The function $c$ is polynomial in $\lambda$, as is seen by evaluating
$\delta_\lambda q-q$ at $X_2=X_3=0$.

If $c$ were nonconstant, there would be $\lambda\in L$ with
$c(\lambda)=1$, since $L$ is algebraically closed.
Then $\delta_\lambda U$ would fix $q$ and have order $p^2$, since
$(\delta_\lambda U)^p=U^p\ne1$. But a $p$-element of
$\operatorname{Aut}_{L[q]}L[q,X_3]$ is a translation in $X_3$,
of order dividing $p$. Hence $c=0$ since $c(0)=0$.
Invariance under every translation over the infinite field $L$
forces $\deg_w q=0$, so $q\in B'$ already over $K$.

Finally differentiate $q=bX_2-X_3^p$ with respect to $w$.
Since $X_1,q\in B'$, we get $\partial_wX_2=0$. The last column
of the Jacobian of $(X_1,X_2,X_3)$ in $u,v,w$ is therefore
$(0,0,\partial_wX_3)^t$. Its determinant is a unit, so
$\partial_wX_3=d_0\in K^*$. Hence $X_3$ has coefficient $d_0$ at $w$, and
$X_3^p$ has coefficient $d_0^p$ at $w^p$. Since $q\in B'$, comparing the
coefficients of $w^p$ in $bX_2=q+X_3^p$ gives $b[w^p]X_2=d_0^p$, impossible for
the nonunit $b$.

\smallskip\noindent\emph{The first two minima.}
Put $d=(p-1)r-1\ge0$ and $s=X_2-b^dX_3$. In the coordinates
$X_1,s,X_3$ the substitution $\theta=\sigma^{p^2}$ translates $X_3$
by $b^r$ and fixes the other two variables. Lemma~\ref{lem:transl}
gives, over the original field,
\begin{equation}\label{eq:theta}
 A^\theta=K[X_1,s,X_3^p-b^{d+1}X_3]=K[X_1,s,q],
 \qquad q=bs-(X_3^p-b^{d+1}X_3).
\end{equation}
Over $\kb$, the increments of $X_2$ and $X_3$ have distinct degrees
greater than one, so $V_1=\kb+\kb X_1$. Thus $m=1$ and we take $f=X_1$.
Since $\sigma q=q+X_1^M$, we have $n\le\mu(q)=p^2+1$.

Choose $g$ as in Lemma~\ref{first}, so $\theta g=g$.
The leading forms of $X_1,q,s$ are $X_1,X_1^{p^2}X_2,-X_1^{dp^2}X_3$
when $d>0$, with the last form replaced by $X_2-X_3$ when $d=0$.
They are algebraically independent. Thus the degree of $g$ is its
weighted degree in these generators, with weights $1,p^2+1,dp^2+1$.
If $n\le p^2$ and $d>0$, then $g\in\kb[X_1]$, a contradiction.
If $n\le p^2$ and $d=0$, then $g\in\kb[X_1,s]$. But
\begin{equation}\label{eq:sincrement}
 \sigma s-s=a+b^dX_1^M+b^{pr-1}(X_1^{Mp}q^{Mp}-X_1^Mq^M)
\end{equation}
has positive $q$-degree. For $g$ of positive $s$-degree the leading
power of $s$ would therefore give $\deg_q(\sigma g)>0$,
contrary to $\sigma g-g\in\kb[X_1]$. Hence $n=p^2+1$.
\end{proof}

\begin{rem}\label{rem:nontri}
The action on $K[X_1,q,X_3]$ is triangular and this subalgebra has
the same fraction field as $A$. The obstruction above concerns the
polynomial ring itself. Kuroda constructed automorphisms of order $p$ in
three variables whose invariant rings contain no coordinate of the
polynomial ring \cite[\S5]{Kur22}. See also \cite{Kur24} for exponentiality at order $p$.
Here $F_r^{(p)}$ fixes the coordinate $X_1$ and still admits no triangular form.

For odd $p$, $F_r^{(p)}$ is wild over $R=K[X_1]$. Indeed,
$\TA(R,2)$ is the amalgam of its affine and triangular groups over
their intersection, since reduced words stay reduced over $K(X_1)$.
A finite-order element is conjugate into one of the factors
\cite[I.4.3]{SerreTrees}. The affine factor has no element of order
$p^2$ for odd $p$, and triangularity over $R$ after conjugation would
give triangularity in three variables. On the other hand $F_r$ is
stably tame over $K$ for every $p$. Composing with the inverse
translation in $X_1$ gives an element of $\GA_2(R)$, to which
\cite{BEW12} applies and gives stable tameness over $R$. As $R$ is
Euclidean, $\GL_N(R)$ is generated by elementary and constant diagonal
matrices. Hence every tame automorphism over $R$ is tame over $K$ when
$X_1$ is regarded as a variable.
\end{rem}

\subsection{Invariant rings and the quotient action}
For every group of order $p^n$ Fleischmann and Woodcock constructed a
triangular action on a polynomial ring in $n$ variables with surjective
transfer and polynomial invariant ring \cite[Theorem~1.1]{FW11}.
Over an algebraically closed field, surjectivity of the transfer means
that the action is free \cite[Corollary~1.4]{FW18}. The groups
$\langle F_r\rangle$ do not act freely, and we show that their
invariant rings are still polynomial.

The subgroup of order $p$ acts by a translation with a nonunit step.
After passing to its invariants, a single projection onto invariants
will give both remaining generators. We use the same projection for
the triangular comparison.

\begin{lem}[A projection by transfer]\label{lift}
Let $\rho$ act on $D=K[Y_1,Y_2,Y_3]$ by
\[
 \rho Y_1=Y_1+1,\qquad \rho Y_2=Y_2+Y_1^M,\qquad
 \rho Y_3=Y_3+R(Y_1,Y_2),
\]
and suppose $\rho^{p^2}=1$. Put $Q=Y_2^p-Y_2$,
$e=Y_1^{p-1}Y_2^{p-1}$ and $\Pi(h)=\Tr_{\langle\rho\rangle}(eh)$.
Then $\Pi(1)=1$ and
\[
 Q_0=\Pi(Q)\in Q+K[Y_1],\qquad z_0=\Pi(Y_3)\in Y_3+K[Y_1,Y_2].
\]
Moreover $D^{\rho^p}=K[Y_1,Q_0,z_0]$ and
$D^\rho=K[Y_1^p-Y_1,Q_0,z_0]$, with $D$ free over $D^\rho$
on the basis $Y_1^iY_2^j$ for $0\le i,j<p$.
\end{lem}
\begin{proof}
We have $\rho^pY_2=Y_2-1$ by \eqref{eq:powersum}, so $|\rho|=p^2$.
Summing $e$ first over $\langle\rho^p\rangle$ gives $-Y_1^{p-1}$,
and summing its $p$ translates gives $1$. Thus $\Pi$ fixes all
invariants. For either generator we use
\[
 \Pi(h)-h=\sum_{\gamma\in\langle\rho\rangle}\gamma(e)(\gamma h-h).
\]
For $h=Y_3$ every summand belongs to $K[Y_1,Y_2]$. For $h=Q$ we
have $\rho^pQ=Q$ and $\rho Q-Q\in K[Y_1]$. Summing first over
$\langle\rho^p\rangle$ therefore gives
$\Pi(Q)-Q=-\sum_{i<p}\rho^i(Y_1^{p-1})(\rho^i Q-Q)\in K[Y_1]$.
Now $D=K[Y_1,Y_2,z_0]$. Apply Lemma~\ref{lem:transl} first to the
translation of $Y_2$ by $-1$ and then, in $K[Y_1,Q_0,z_0]$, to the
translation of $Y_1$ by $1$. This gives the two rings and the basis.
\end{proof}

\begin{prop}[Invariants of $F_r$]\label{prop:nontri-inv}
Let $r\ge1$, let $F=F_r$, $b$, $q$, $a$ be as in Proposition~\ref{prop:nontri},
$C=\langle F\rangle$, $\theta=F^{(p^2)}$, $U=F^{(p)}$, $s=X_2-b^{(p-1)r-1}X_3$ and
$t=X_3^p-b^{(p-1)r}X_3$.
\begin{enumerate}
\item $A^\theta=K[X_1,s,t]=K[X_1,q,s]$, and $A$ is free over $A^\theta$ with basis $1,X_3,\dots,X_3^{p-1}$.
\item There is $w_0\in s+K[X_1,q]$ fixed by $\sigma$. With $Q=q^p-q$
one has $A^{\langle U\rangle}=K[X_1,Q,w_0]$.
\item There is $L\in K[X_1]$ such that $Q_0=Q-L(X_1)$ is fixed by
$\sigma$, and
\[
 A^C=K[X_1^p-X_1,\,Q_0,\,w_0]\cong K^{[3]},\qquad
 A=\bigoplus_{0\le i,j,l<p}A^C\,X_1^iq^jX_3^l .
\]
\item $\Tr_C(A)=b^{(p-1)r}A^C=\Jac(X_1^p-X_1,Q_0,w_0)\,A^C$, and
$\Jac(X_1^p-X_1,Q_0,w_0)=-b^{(p-1)r}$.
\end{enumerate}
\end{prop}
\begin{proof}
(1) This is \eqref{eq:theta} and the basis in Lemma~\ref{lem:transl}.

(2)--(3) On $A^\theta=K[X_1,q,s]$ we have $\sigma^{p^2}=1$,
$\sigma q=q+X_1^M$ and $\sigma s-s\in K[X_1,q]$ by
\eqref{eq:sincrement}. Apply Lemma~\ref{lift} to $(X_1,q,s)$.
It gives $w_0=\Pi(s)$ and $Q_0=\Pi(q^p-q)$, the two invariant rings
and the basis $X_1^iq^j$ over $A^C$ in $A^\theta$. Adjoining the
basis from (1) gives the asserted basis of $A$.

(4) Factor the full transfer through $A^\theta$, then through
$A^{\langle U\rangle}$. By Lemma~\ref{lem:transl} the first image is
$b^{(p-1)r}A^\theta$. The next two translations have unit steps $-1$
and $1$, so their transfers are surjective on the respective rings.
Since $b$ is invariant, the final image is $b^{(p-1)r}A^C$.
The changes of generators in (2) and (3)
are triangular, with $\dd(X_1^p-X_1)=-\dd X_1$ and $\dd Q_0\in-\dd q+K[X_1,q]\dd X_1$, so
$\Jac(X_1^p-X_1,Q_0,w_0)=\Jac(X_1,q,s)$. As $\dd b=0$, $\dd q=b\,\dd X_2$ and
$\dd s=\dd X_2-b^{(p-1)r-1}\dd X_3$, whence $\Jac(X_1,q,s)=-b^{(p-1)r}$.
\end{proof}

\begin{cor}[Comparison with triangular elements]\label{rem:Tr}
For $r\ge1$ put $T_r=(X_1+1,X_2+X_1^M,X_3+b^rX_1^MX_2^M)\in\JI_3(K)$.
The elements $F_r$ and $T_r$ have order $p^3$ and conjugate powers with exponent $p^2$. There is a $K$-algebra isomorphism
\[
 A^{\langle F_r^{(p^2)}\rangle}\longrightarrow A^{\langle T_r^{(p^2)}\rangle}
\]
intertwining the induced actions of $F_r$ and $T_r$. It identifies the
full invariant rings and their transfer ideals. No such isomorphism
extends to a $K$-algebra automorphism of $A$.
\end{cor}
\begin{proof}
Lemma~\ref{lem:extension}(2) with $u=b^rX_1^M$, $v=X_2$ and $e=-1$ gives
$T_r^{(p^2)}=(X_1,X_2,X_3+b^r)$.
In the coordinates $X_1,s,X_3$ of Proposition~\ref{prop:nontri-inv} this
is also the formula for $F_r^{(p^2)}$. Both difference ideals are $(b^r)$.

For $T_r$ the invariants of the last power form $K[X_1,X_2,t]$, where
$t=X_3^p-b^{(p-1)r}X_3$. Writing $E=b^rX_1^MX_2^M$, we have
$t\circ T_r-t=E^p-b^{(p-1)r}E\in K[X_1,X_2]$.
Since $T_r^{(p^2)}$ fixes $K[X_1,X_2,t]$ pointwise, Lemma~\ref{lift}
with $(Y_1,Y_2,Y_3)=(X_1,X_2,t)$ gives an invariant $t_0\in t+K[X_1,X_2]$.
Its basis, combined with $1,X_3,\ldots,X_3^{p-1}$ from Lemma~\ref{lem:transl},
gives freeness of rank $p^3$ over the full invariant ring for $T_r$.
Thus the assignment
\[
 (X_1,q,w_0)\longmapsto(X_1,X_2,t_0)
\]
intertwines the actions. The full transfer ideals on the two sides
are both generated by $b^{(p-1)r}$. Indeed, on either side the last
subgroup translates $X_3$ by $b^r$, and the quotient has an element
of transfer one by Lemma~\ref{lift}. The isomorphism fixes $b$, so it identifies these ideals.
Suppose an extension $\varphi$ existed, and let $\sigma,\tau$ denote
substitution by $F_r$ and $T_r$, respectively. Then
$\tau^{-1}\varphi\sigma\varphi^{-1}$ fixes $K[X_1,X_2,t]$ pointwise.
An automorphism fixing this ring sends $X_3$ to $X_3+i b^r$ for some
$i\in\F_p$, by the equation defining $t$. Thus
$\varphi\sigma\varphi^{-1}=\tau^{1+i p^2}$, a triangular automorphism.
This contradicts Proposition~\ref{prop:nontri}.
\end{proof}

For every $r$ the quotient of $\langle F_r\rangle$ by its
subgroup of order $p$ acts on the invariants of that subgroup through the
same model
\[
 (Y_1,Y_2,Y_3)\longmapsto(Y_1+1,\,Y_2+Y_1^M,\,Y_3)
\]
on $K[Y_1,Y_2,Y_3]$. Thus the quotient action does not depend on $r$. The full
transfer ideal determines $r$ through the multiplicity of the factor
$Y_1^p-Y_1$ in its generator $(Y_1^p-Y_1)^{p(p-1)r}$.

For $T_r$ the second minimum is $M$ by Proposition~\ref{prop:extgap}
and $\mu(X_2)=M$ if $p>2$. For $p=2$ this follows directly from
$V_1=K+KX_1$ and $\mu(X_2)=2$. For $F_r$ it is $p^2+1$.
Since the minima depend on coordinates, we need a different argument
to distinguish the groups up to conjugacy.

\subsection{Conjugacy on the orbit strata and on affine space}

There are two possible orbit lengths. We first compare the actions
on each set of orbits of a given length, then ask whether the two
comparisons can be made by a single change of coordinates.

\begin{prop}[Conjugacy on the two orbit strata]\label{prop:cremona}
Let $\Omega=\{X_1^p-X_1\ne0\}$ and let $D$ be its reduced complement.
For every prime $p$, the elements $F_r,T_r$ for $r\ge1$ are all
conjugate over $K$ on $\Omega$, and they are all conjugate over $K$ on $D$.
The orbit lengths there are $p^3$ and $p^2$, respectively.
The cyclic groups they generate are pairwise nonconjugate in
$\GA_3(\kb)$.
\end{prop}
\begin{proof}
\emph{On $\Omega$.} The calculation in Proposition~\ref{prop:nontri}
gives a single map $\Phi=(X_1,q,X_3+q)$, independent of $r$, with
$\Phi\circ F_r=T_r\circ\Phi$. On $\Omega$ it is invertible.
The map $(X_1,X_2,X_3/b^r)$
conjugates $T_r$ to $W$. Every orbit has length $p^3$ since
$W^{(p^2)}$ translates the last coordinate by $1$.

\smallskip\noindent\emph{On $D$.} Each listed map $S$ permutes the
planes $D_i=\{X_1=i\}$, $i\in\F_p$, cyclically. It therefore suffices
to compare the first returns to $D_0$. On $D$ each step translates
$(X_2,X_3)$ by a vector depending only on $X_1$. Since
$\sum_{i\in\F_p}i^M=-1$, the return vectors for $F_r$ and $T_r$ are
respectively
\[
 \left(\sum_{i\in\F_p}a(i),1\right),\qquad (-1,0).
\]
Both are nonzero. Thus the orbits have length $p^2$, and the returns
are linearly conjugate over $K$. For any two such maps $S,S'$ let
$L$ conjugate their returns on $D_0$. On $D_i$, $0\le i<p$, take
$(S')^{(i)}\circ L\circ(S^{(i)})^{-1}$. These maps give an
automorphism of the disjoint union $D$. The return identity gives
the conjugacy also at the step from $D_{p-1}$ to $D_0$.

\smallskip\noindent\emph{On affine space.}
For either group with parameter $r$ the unique subgroup of order $p$ has
difference ideal $(b^r)$. This ideal is independent of the generator,
since any two generators are powers of one another. Conjugacy of
groups with parameters $r$ and $r'$ induces an automorphism carrying $(b^r)$ to
$(b^{r'})$. In the factorization
\[
 b^r=\prod_{\alpha\in\F_p}(X_1-\alpha)^{pr}
\]
every prime factor has multiplicity $pr$. Unique factorization gives
$r=r'$. At a fixed index $r$ the two ideals coincide, but the subgroups
of order $p^2$ are distinguished by triangularizability
(Proposition~\ref{prop:nontri}).
\end{proof}
Together with Proposition~\ref{prop:nontri-inv} and
Corollary~\ref{rem:Tr}, this proves Theorem~\ref{thmC}.

\begin{rem}[Cycles over finite fields]\label{rem:cycles}
On $D$ the proof of Proposition~\ref{prop:cremona} repeats the
calculation of the opening example. It computes the translation left
after the first coordinate returns. Over a finite field this determines
the cycle structure. On $\F_Q^3$, where $Q$ is any power of $p$, each
$F_r$ and $T_r$ has
\[
 \frac{Q^2}{p}\ \text{cycles of length }p^2
 \qquad\text{and}\qquad
 \frac{(Q-p)Q^2}{p^3}\ \text{cycles of length }p^3,
\]
since the $p$ planes contain $pQ^2$ points. Thus over every finite
extension of $\F_p$ the permutations are conjugate. Even over
$\overline{\F}_p$ no polynomial change of coordinates conjugates
two distinct groups in the family.
\end{rem}

\begin{rem}[Roots of an elementary automorphism]\label{rem:roots}
For $r\ge1$ let $H_r=(X_1,X_2,X_3+b^r)$ and
$S_r=(X_1,\,X_2-b^{pr-r-1}X_3,\,X_3)$, where $pr-r-1\ge0$. Put
$F_r'=S_r\circ F_r\circ S_r^{-1}$. Since $b\circ F_r=b$ and the
entries of the Jacobian matrix of $S_r$ lie in $K[b]$, we have
$F_r'\in\JI_3(K)$. The formula for $F_r^{(p^2)}$ gives
\[
 T_r^{(p^2)}=(F_r')^{(p^2)}=H_r\ne\id .
\]
Thus $T_r^{(p)}$ and $(F_r')^{(p)}$ are $p$th roots of $H_r$ in
$\JI_3(K)$. The first is triangular and the second is not
triangularizable over $\kb$ by Proposition~\ref{prop:nontri}.
In particular the centralizer of $H_r$ in $\GA_3(\kb)$ does not act
transitively by conjugation on the set of $p$th roots of $H_r$, since
triangularizability is invariant under conjugation.
\end{rem}

\begin{que}\label{que:extremal}
Let $p>2$. Does
every $F\in\JI_3(K)$ of order $p^3$ admit a polynomial coordinate $f$ with
$f\circ F=f+\epsilon$, $\epsilon\ne0$?
\end{que}
\noindent The elements $F_r$ have such a coordinate, namely $X_1$. If $f$ is
such a coordinate, then $F^{(p)}$ fixes $f$, and the action of $F^{(p)}$ is that of an automorphism of a
polynomial ring in two variables over $K(f)$, as in Lemma~\ref{lem:fixcoord}.
A positive answer would therefore reduce the study of the elements of order
$p^3$ to plane automorphisms of order $p^2$ over a rational function field.

\appendix
\section{Differentials and the second minimum}\label{third}
Throughout this appendix $K$ is algebraically closed and $p>2$.
We first prove Lemma~\ref{ind}. The issue is that an exact differential
with coefficients in $B=K[f,g]$ determines its primitive only up to a
$p$th power. We must control the orbit degree of the root to put it in
$B$ by minimality. We then exclude the exceptional case in characteristic
three and prove the estimate for the second minimum.

\subsection*{Two consequences of minimality}
Each $f-\alpha$ is irreducible. In a nontrivial factorization, each
factor has orbit degree at most $m-1$ since the other factor stays
nonconstant in every translate. The same argument for $g-\beta_0$
would put both factors in $K[f]$, which is impossible. Thus $g$ is
nonconstant modulo each $f-\alpha$. Otherwise $f-\alpha$ divides an
irreducible $g-\beta_0$. As $K$ is algebraically closed, the image of
$g$ in $A/(f-\alpha)$ is transcendental over $K$. Consequently
\begin{equation}\label{cancel}
      P(f)u\in B,\quad u\in A,\quad 0\ne P\in K[T]
          \quad\Longrightarrow\quad u\in B .
\end{equation}
Indeed, reduce the polynomial in $f,g$ modulo a linear factor of $P(f)$
and cancel that factor in all coefficients. Iterate. Equivalently,
$A\cap K(f)[g]=B$.

\begin{lem}[Weighted primitive]\label{lem:wprim}
Let $K$ be perfect, $A=K[X_1,\ldots,X_d]$, and let $f_1,\ldots,f_r\in A$ have linearly independent differentials. Give $B=K[f_1,\ldots,f_r]$ the weighted degree $W$ with $W(f_i)=m_i>0$ and $W(0)=-\infty$. If $u\in A$ satisfies $\dd u=\sum_ib_i\,\dd f_i$ with $b_i\in B$, then $u=P+w^p$ with $P\in B$ and $w\in A$. We may take $P$ with no monomial in $K[f_1^p,\ldots,f_r^p]$ and with
\[
 W(P)\le\max_i\{W(b_i)+m_i\}.
\]
If $\mu(f_i)\le m_i$ for all $i$, then $p\,\mu(w)\le\max\{\mu(u),W(P)\}$.
\end{lem}
\begin{proof}
Let $L=\operatorname{Frac}A$. Complete $\dd f_1,\ldots,\dd f_r$ to a
basis of the differentials of $L$ by differentials of variables
$t_{r+1},\ldots,t_d$. Since $[L:L^p]=p^d$, the elements
$f_1,\ldots,f_r,t_{r+1},\ldots,t_d$ form a $p$-basis of $L$ over $L^p$. Write
$u=\sum_{\alpha,\beta}c_{\alpha\beta}^pf^\alpha t^\beta$ with $c_{\alpha\beta}\in L$ and
exponents in $[0,p-1]$. The coefficient of $\dd t_j$ in $\dd u$ is
$\sum\beta_jc_{\alpha\beta}^pf^\alpha t^{\beta-e_j}$, and it vanishes. By uniqueness of
the expansion, $c_{\alpha\beta}=0$ whenever $\beta\ne0$, so
$u=\sum_\alpha c_\alpha^pf^\alpha$. Then $b_i=\sum_\alpha\alpha_ic_\alpha^pf^{\alpha-e_i}$. As $K$
is perfect, $B=\bigoplus_\gamma B^pf^\gamma$ over $0\le\gamma_j<p$, and comparing with
the expansion of $b_i\in B$ gives $c_\alpha^p\in B^p$ whenever $\alpha_i\ne0$. Put
$P=\sum_{\alpha\ne0}c_\alpha^pf^\alpha\in B$. The summands of an element of
$\bigoplus_\gamma B^pf^\gamma$ have disjoint monomial supports in the $f_j$, so $W$ of
the element is the maximum of $W$ of its summands. For $\alpha_i\ne0$ this gives
$W(c_\alpha^pf^\alpha)=W(c_\alpha^pf^{\alpha-e_i})+m_i\le W(b_i)+m_i$, whence the bound for
$W(P)$. Finally $u-P=c_0^p\in A\cap L^p=A^p$. The last assertion follows from
$\mu(P)\le W(P)$ and $\mu(w^p)=p\mu(w)$.
\end{proof}

\begin{proof}[Proof of Lemma~\ref{ind}]
We suppose that the three differentials are dependent and show that $h\in B$.
The proof has three steps. In Step~1 we construct a primitive in $B$ of a
multiple of $h$, up to a $p$th power, and bound the orbit degree of the root. In
Step~2 this bound settles all cases except the one in which the transverse
derivatives of $g$ are constant and $\ell\le m+n-2$. In Step~3 we exclude the
remaining case by describing the elements of $B$ of orbit degree at most
$m+n-2$.

\medskip\noindent\textbf{Step 1. A primitive with controlled orbit degree.}\par\smallskip
Suppose $\Jac(f,g,h)=0$. Write $A_1=a(f)^p\ne0$ and $B_1=b(f)^p$
after possibly interchanging $X_2,X_3$. We have $A_1h_{X_3}=B_1h_{X_2}$.
Since $\mu(h)=\ell$, all derivatives of positive order of $h$ lie in
$B$. In $B$ one has $\partial_{X_2}=A_1\partial_g$, where $\partial_g$
denotes formal differentiation in the independent variables $f,g$.
The weighted bound of Lemma~\ref{lem:wprim} does not yet apply
directly to our degree estimates. We know only the orbit degrees of
the derivatives. We therefore construct a primitive explicitly, first
in $g$ and then in $f$. Put
\[
 P_1=\sum_{j=1}^{p-1}\frac{(-1)^{j-1}}{j!}g^j\partial_g^{j-1}h_{X_2},
 \qquad s=A_1h-P_1 .
\]
Then $\partial_g^{p-1}h_{X_2}=0$ since $\partial_{X_2}^p h=0$.
Differentiating the sum and canceling consecutive terms gives
$\partial_g P_1=h_{X_2}$. Hence $s_{X_2}=s_{X_3}=0$ and $s_{X_1}\in B$.
Thus $s\in A^p[f]$. Use the projection from \eqref{extract}
with $d=\partial_{X_1}$ and $z=f$. Then
\[
 P_2=s-\pi_f(s)=\sum_{i=1}^{p-1}\frac{(-1)^{i-1}}{i!}
 f^i\partial_{X_1}^i s\in B,\qquad A_1h=P_1+P_2+w^p.
\]
Indeed $s_{X_1}\in B$, the ordinary derivatives preserve $B$ and
$\pi_f(s)\in A^p$. Both projections thus give polynomial expressions
whose orbit degrees can be estimated before applying minimality.

Put $a_0=\mu(A_1)\le n-1$. The identity
$A_1^{j-1}\partial_g^{j-1}h_{X_2}=\partial_{X_2}^j h$ and \eqref{lin} bound the
$j$th summand of $P_1$ by $\ell+j(n-1)-(j-1)a_0$. This last expression
is nondecreasing in $j$, and its value at $p-1$ dominates $\ell+a_0$.
The second projection adds at most $(p-1)(m-1)$. Therefore
\[
 p\mu(w)\le \ell+(p-1)(m+n-2)-(p-2)a_0 .
\]

\medskip\noindent\textbf{Step 2. Reduction to constant transverse derivatives.}\par\smallskip
If $a$ is nonconstant, $a_0\ge pm$ and the right side is below $p\ell$,
since the difference is at least
$(p-1)(\ell-n)+(p^2-3p+1)m+2(p-1)>0$.
Then $w\in B$ and \eqref{cancel} gives $h\in B$. Interchanging $X_2,X_3$
also excludes a nonconstant $b$. With $a,b$ constant the same argument
works if $\ell>m+n-2$. We are left, after a linear coordinate change,
with
\begin{equation}\label{late}
 \dd g=C(f)\dd X_1+\dd X_2,\qquad h_{X_3}=0,\qquad n\le\ell\le D_0=m+n-2 .
\end{equation}

\medskip\noindent\textbf{Step 3. Elements of $B$ of small orbit degree.}\par\smallskip
Set $V_0'=B\cap V_{D_0}$, $N_{X_2}=\partial_{X_2}|_B=\partial_g$ and
$L_1=K[f]+Kg$. For brevity we suppress the argument $f$ in univariate
coefficients. By \eqref{late}, $\partial_{X_3}$ vanishes on $B$. Give $B$ the
weighted degree $W$ with $W(f)=m$, $W(g)=n$. On $L_1$ it agrees with
$\mu$ by \eqref{lin}, and $W(C)=\mu(C(f))\le n-1$.

If $R\in A$ has orbit degree $\rho$ and satisfies $R_{X_3}=0$ and
$R_{X_1},R_{X_2}\in L_1$, then
\begin{equation}\label{prim}
 R=P+w^p,\qquad P\in B,\qquad W(P)\le\rho+m+n-2,\qquad p\mu(w)\le\max\{\rho,W(P)\} .
\end{equation}
Indeed $\dd R=(R_{X_1}-CR_{X_2})\,\dd f+R_{X_2}\,\dd g$, where $W(R_{X_1}),W(R_{X_2})\le\rho-1$
and $W(CR_{X_2})\le\rho+n-2$. Apply Lemma~\ref{lem:wprim}. If moreover
$W(P)<pn$ and $w\in K[f]$, then $R\in B$ has degree below $p$ in $g$,
so it is determined by $N_{X_2}R$ up to an element of $K[f]$.

\smallskip\noindent\emph{The case $p=3$.}
We first prove
\begin{equation}\label{kernel}
                   V_0'\cap\ker N_{X_2}^2\subseteq L_1 .
\end{equation}
Choose a counterexample $R$ of least orbit degree $\rho$.
Its derivatives still lie in the left side, hence belong to $L_1$.
Since $R_{X_2X_2}=0$, write
$R_{X_2}=B_2(f)$ and $R_{X_1}=eg+D_2(f)$ with $e\in K$.
The mixed derivatives give $B_2'=e$, so $B_2=eT+Q(T)^3$.
If $\deg B_2\le1$, apply Lemma~\ref{lem:wprim} to
\[
 \dd R=(eg+D_2-CB_2)\,\dd f+B_2\,\dd g .
\]
It gives $W(P)\le\max\{\rho+m-1,n+2m-1,m+n\}<3n$.
Otherwise $\deg B_2\ge3$, so $3m\le\rho-1\le m+n-3$.
Then \eqref{prim} gives $W(P)\le2m+2n-4<3n$.
In both cases $w\in K[f]$ and $R$ has degree below three in $g$.
Thus $R=B_2g+Q_1(f)$, and $\rho<m+n$ forces $B_2$ to be constant
by \eqref{lin}. This proves \eqref{kernel}.

Since $\partial_{X_2}^3=0$, \eqref{kernel} gives $h_{X_2}\in L_1$.
Then $h_{X_2X_2}\in K$, so $\partial_{X_2}^2h_{X_1}=0$ and
$h_{X_1}\in L_1$ as well. In \eqref{prim} with $R=h$ we obtain
$3\mu(w)\le\ell+m+n-2<3\ell$. Hence $w\in B$ and $h\in B$,
a contradiction.

\smallskip\noindent\emph{The case $p\ge5$.}
We show that $W(R)\le2n$ for every $R\in V_0'$. The key observation
is that cancellation of a term of larger weight would force the same
cancellation in the derivative with respect to $g$.

Choose a counterexample $R$ of least orbit degree. Its first derivatives
have weight at most $2n$. Since
$\dd R=(R_{X_1}-CR_{X_2})\,\dd f+R_{X_2}\,\dd g$,
Lemma~\ref{lem:wprim} gives
\[
 R=P+w^p,\quad W(P)\le\max\{3n-1+m,3n\}<4n<pn .
\]
Thus $\mu(w)<n$, so $w\in K[f]$ and $W(w^p)=\mu(w^p)<4n$.
Put $s=W(R)$ and let $Q(Y,Z)$ be the part of weight $s$ in $R$,
with weights $m,n$ on $Y,Z$. Since $2n<s<4n$, we have
$\deg_Z Q\le3$. If $\deg_Z Q\le1$, then \eqref{lin} gives
$\mu(Q(f,g))=s$ and terms of smaller weight cannot cancel it.
Thus $\deg_Z Q\ge2$ and $s\ge2n+m$.

Write $F_0$ for the leading form of $f$ and $G_\eta$ for the
degree-$n$ part of $\eta g$, possibly zero. Since $s-n\ge m+n>D_0$,
comparison in degrees $s$ and $s-n$ for $\eta R$ and
$\eta(\partial_{X_2}R)=\eta(\partial_gR)$ gives
\[
 Q(F_0,G_\eta)=Q_Z(F_0,G_\eta)=0\qquad(\eta\in G).
\]
Choose $u$ with $u^m=F_0$ in an algebraic closure of $\operatorname{Frac} A$.
By weighted homogeneity every $G_\eta/u^n$ is a multiple root of
$Q(1,Z)$. This nonzero polynomial has degree at most three, hence
has at most one multiple root. All the ratios therefore equal a
single $\lambda\in K$, nonzero since $\mu(g)=n$.

If $m\nmid n$, the $Z$-exponents in $Q$ are congruent modulo
$m/\gcd(m,n)\ge2$. Hence $Q(1,Z)$ has at most two terms.
Their exponents differ by less than $p$, so it cannot have a
nonzero multiple root. Thus $m\mid n$ and
$\mu(g-\lambda f^{n/m})<n$, a contradiction.
This proves the weight bound. Applying the same primitive estimate
to $h$, whose first derivatives belong to $V_0'$, gives
$h=P+w^p$ with $\mu(w)<n$, again impossible.

The derivatives of $h$ belong to $B$ by minimality independently of
the assumption of dependence. Finally $D\le3\ell-3<p\ell$.
\end{proof}

\subsection*{Excluding the exceptional case in characteristic three}
The transfer would force a nonzero sixth power of $U-1$. There are
only six derivative steps available, two in each direction. We first
determine the low-degree polynomials that can occur as coefficients.
We then show that the two steps in the first direction cannot both
contribute to the sixth power.

\begin{proof}[Proof of Proposition~\ref{prop:exc}]
Put $U=\sigma^3$.
Suppose that $U$ fixes $B=K[f,g]$ pointwise. Take a third minimum $h$,
write $D=m+n+\ell-3$, $T=U-1$, $\Delta=\sigma-1$ and
$d_i=\partial_{X_i}$. We denote partial derivatives by subscripts.
By Proposition~\ref{oddstep} and its proof,
\[
 k=Th\in K^*,\qquad 2\ell\le2m+n-4,\qquad \ell\le2m-4,\qquad T^6 V_D\ne0 .
\]
Here $T$ commutes with the three derivatives and kills their common kernel
on $V_D$, since $D<3\ell$ and $U$ fixes $B$. By Lemma~\ref{lem:short}
we may assume $\dd f=\dd X_1$ and $\dd g=C(f)\dd X_1+\dd X_2$ with $C$
and $\beta$ affine.

We first show that $D\ge3n$. Otherwise the common kernel of the derivatives
on $V_D$ consists of cubes of polynomials in $K[f]$ of orbit degree
below $n<2m$, so its dimension is at most two.
Lemma~\ref{lem:socsize} would give $T^6 V_D=0$.
Combining $D\ge3n$ with $2\ell\le2m+n-4$ gives
\begin{equation}\label{eq:tightn}
 2n+3\le m+\ell,\qquad 3n\le4m-10 .
\end{equation}

\smallskip
\noindent\emph{Polynomials of small orbit degree.}
Put $L_0=K+Kf+Kg$. By \eqref{eq:tightn},
$\ell<2m$, $n+m/3<2m$ and $2n<3m$. Give $B$ the weights
$W(f)=m$ and $W(g)=n$. We first note that
\begin{equation}\label{eq:shortprimitive}
 \begin{aligned}
 R_3=0,\quad R_1\in L_0+Kf^2,\quad R_2\in L_0
 &\ \Longrightarrow\ R=P+w^3,\\
 &\hspace{10mm}P\in B,\quad W(P)\le2n .
 \end{aligned}
\end{equation}
Indeed, take the primitive in Lemma~\ref{lem:wprim} with
$P_g=R_2$ and $P_f=R_1-CR_2$. These derivatives have ordinary degrees
at most one and two in $f,g$, respectively. Since $P$ contains no
monomials in $K[f^3,g^3]$, it has degree at most three. Its cubic
part has zero $g$-derivative and hence lies in $K[f^3,g^3]$,
so it vanishes. Thus $P$ is at most quadratic.

We claim that
\begin{equation}\label{eq:fixedsmall}
                   V_{2m-1}^U=L_0 .
\end{equation}
First, $h_i\in B$ and $\partial_{X_3}B=0$ imply that $h_3$ has
zero differential. It is a cube of orbit degree below $3m$, hence
constant, and is nonzero by Lemma~\ref{ind}.
Choose $R\in V_{2m-1}^U\setminus L_0$ of least orbit degree.
All $R_i$ belong to $L_0$ by minimality and commutation with $U$.
As for $h_3$, we get $R_3\in K$. If $R_3\ne0$, then $R\notin B$
and $\mu(R)\ge\ell$. In this case the $h_i$ also belong to $L_0$,
since they are $U$-fixed and have orbit degree below $\mu(R)$.
Thus \eqref{eq:shortprimitive} applies to $R-(R_3/h_3)h$ in either
case. The root is constant since $\max\{2m,2n\}<3m$.
Applying $T$ now gives $R_3=0$ because $Th=k\ne0$.

Consequently $R$ is at most quadratic in $f,g$. A nonzero homogeneous
quadratic part would factor over $K$ as $L_1L_2$ with $L_i$ nonzero
linear forms in $f,g$. Each $\mu(L_i)$ is at least $m$.
The part of degree $\mu(L_i)$ of $\sigma^j L_i$ depends affinely
on $j\in\F_3$, since $\beta$ is affine and the terms quadratic in
$j$ in $\sigma^j g$ are constants. Thus at most one $j$ loses degree
for each factor. Some $j$ realizes both maxima, giving
$\mu(L_1L_2)\ge2m$. The lower terms have orbit degree at most $n<2m$,
a contradiction. This proves \eqref{eq:fixedsmall}.

In particular $h_i\in L_0$. Apply \eqref{eq:shortprimitive} to
$h-h_3 X_3$ to obtain $P$ of weight at most $2n$ with
$\dd(h-P)=h_3\,\dd X_3$. Take $P_1'=C$ with $\deg P_1\le2$.
Then $g_0=g-P_1(f)$ and $h_0=(h-P)/h_3$ lie in $V_D$, since
$2n\le D$. We have $\dd g_0=\dd X_2$, $\dd h_0=\dd X_3$ and
$Tg_0,Th_0\in K$.

\smallskip
\noindent\emph{The sixth power of the difference operator.}
We can now use the second assertion of Lemma~\ref{six}.
Indeed $f,g_0,h_0$ have the required derivatives, $Tf=0$, and
$Tg_0,Th_0$ are constant. Since $T^6V_D\ne0$, there exists
$y\in M_{V_D}$ with $Ty\notin K$. This strengthens the conclusion
used in Proposition~\ref{oddstep}.

\smallskip
\noindent\emph{The final degree comparison.}
Write $y=f c^3+w^3$.
Such a decomposition exists since $y_1$ has zero differential, so $y_1=c^3$
and $y-fc^3$ has zero differential as well. As $3\mu(c)\le D-1<3\ell$,
minimality gives $c\in B$, which is fixed by $U$. Hence
$c\in V_{2m-1}^U=L_0$. Thus $\Delta^2 c$ is constant. Since
$\sigma f=f+\epsilon$, reduction modulo the additive subgroup $A^3$ gives
$\Delta^2 y=\lambda f+z^3$ for $\lambda=(\Delta^2 c)^3$.
Here $3\mu(z)\le D<3\ell$, so $z\in B$ and $z\in L_0$ as well. Therefore
\[
 (Tw)^3=Ty=\Delta^3y=\lambda\epsilon+(\Delta z)^3,
 \qquad Tw=af+b,\quad a\in K^*,\ b\in K .
\]
Also $\mu(c)\le n$ and $w^3=y-fc^3$ give
$\mu(w)\le\max(D/3,n+m/3)<2m$.
Since $T$ commutes with the derivatives, $Tw_1=a$ and $Tw_2=Tw_3=0$.
With $\lambda_0=a/k$, \eqref{eq:fixedsmall} gives
\[
 w_1-\lambda_0 h,\quad w_2,\quad w_3\in L_0 .
\]
Comparing mixed derivatives gives $w_{32}=w_{23}=0$ and
$w_{31}=w_{13}=\lambda_0 h_3$. Hence $w_3=\lambda_0 h_3 f+b_3$
with $b_3\in K$. Also
$\lambda_0 h_2=w_{21}-\partial_{X_2}(w_1-\lambda_0 h)\in K+Kf$.
Write $h_1=\nu g+L(f)$ with $L$ affine. If $C'=0$, then $w_{21}$
is constant, hence $h_2$ is constant and $\nu=h_{21}=0$.
If $C'\ne0$, write $w_1-\lambda_0h=a_1g+b_1f+c_1$ with $a_1,b_1,c_1\in K$.
Differentiating twice with respect to $X_1$ and using $w_{111}=0$ gives
$\lambda_0h_{11}=-a_1C'\in K$. Since $h_{11}=\nu C+L'$ and $C$ is
nonconstant, $\nu=0$. Then $h_{21}=h_{12}=0$ and $h_2\in K+Kf$, so $h_2$
is constant in both cases.

Put $Z=w-(w_3/h_3)h$. Since $(w_3/h_3)_1=\lambda_0$,
$h_2\in K$ and $h_1\in K+Kf$, we have $Z_3=0$, $Z_2\in L_0$ and
$Z_1\in L_0+Kf^2$. Since $\lambda_0\ne0$ and $\mu(w)<2m$,
\eqref{lin} and \eqref{eq:tightn} give
\[
                 2n<m+\ell=\mu(Z)<3m .
\]
But \eqref{eq:shortprimitive} gives $Z=P+u^3$ with $W(P)\le2n$.
The root $u$ must be constant, contradicting $\mu(Z)>2n$.
\end{proof}

\subsection*{The second minimum at extremal order}

\begin{proof}[Proof of Proposition~\ref{prop:extgap}]
If $U$ fixed $g$, Proposition~\ref{oddstep} would force $p=3$,
contrary to Proposition~\ref{prop:exc}. Thus $Ug\ne g$ and
$\epsilon\ne0$ by \eqref{action}. Since $U$ fixes $f$ and $\sigma^{p^2}$
fixes $B$, the action on $B$ has order $p^2$. Write
$v=(a^p,b^p)^t$ as a column of univariate polynomials. Since the
pullback of $\dd X_1$ is $\dd X_1$, the constant matrix and the differential
comparison in \eqref{form} give
\[
 (J_F)^t=\begin{pmatrix}1&u\\0&M_0\end{pmatrix},\qquad
 v(T+\epsilon)=M_0^{-1}v(T),\qquad
 \beta'= C(T+\epsilon)-C(T)+u v(T+\epsilon)
\]
for a constant row $u$ and a unipotent $2$ by $2$ matrix $M_0$.
There is a primitive $P$ of $C$ of degree at most $\deg C+1$ when
$C\ne0$. Indeed subtract $a(f)^p X_2+b(f)^p X_3$ from $g$ and use the
one-variable integration in Lemma~\ref{first}. Take $P=0$ if $C=0$.
With $\Delta_\epsilon P=P(T+\epsilon)-P(T)$ this gives
\[
 \beta-\Delta_\epsilon P=T u v(T+\epsilon)+\rho(T)^p .
\]
The two terms on the right have exponents respectively $1$ and $0$
modulo $p$. Their degrees after substitution of $f$ are therefore
separately bounded by $n$, since $\mu(\beta(f))\le n$ and
$\mu((\Delta_\epsilon P)(f))\le n-1$.

Let $S$ act by $T\mapsto T+\epsilon$ and put $\Delta=S-1$.
Summing the translates of $\beta$ eliminates the difference $\Delta P$,
since $\Delta^p=0$. Hence
\[
 Ug-g=(\Delta^{p-1}\beta)(f)
     =\bigl(\Delta^{p-1}(T\,u\,Sv)+(\Delta^{p-1}\rho)^p\bigr)(f).
\]
Here we used $\sum_{i\in\F_p}S^i=\Delta^{p-1}$ and the commutation
of $\Delta$ with Frobenius.

The first summand is controlled by the size of the constant matrix.
We have $\Delta^2T=0$ and $\Delta^2v=(M_0^{-1}-I_2)^2v=0$.
The product estimate of Lemma~\ref{lem:depth} gives
$\Delta^3(T\,u\,Sv)=0$. This suffices for $p\ge5$.
If $(J_F-I_3)^2=0$, then $u(M_0-I_2)=0$, so $\Delta(u\,Sv)=0$
and already $\Delta^2(T\,u\,Sv)=0$.

Whenever the first summand vanishes, $\Delta^{p-1}\rho\ne0$.
Since $\Delta$ lowers ordinary degree, $\deg\rho\ge p-1$ and
$n\ge p(p-1)m$. In the remaining case $p=3$ and
$\Delta^2(T\,u\,Sv)\ne0$. Thus $u\,Sv$ is nonconstant and belongs
to $K[T^3]$. It has degree at least three, so $T\,u\,Sv$ has degree
at least four. The separate bound for this term gives $n\ge4m$.
\end{proof}
\section{Two close minima in characteristic two}\label{app:two}
Here $K$ is algebraically closed, $p=2$ and $F\in\CJ_3(K)$ has
$2$-power order. We prove Lemma~\ref{lem:smallCJ} with the filtration
of $\langle\sigma\rangle$. There are two steps. We find a third
polynomial $w$ fixed by $\sigma^4$ whose differential is independent
of $\dd f,\dd g$. We then show that the transfer for a group of
order at least eight cannot be nonzero in the resulting degree range.

\begin{proof}[Proof of Lemma~\ref{lem:smallCJ}]
Write $u_i=\partial_{X_i}u$ and similarly for higher derivatives.
Since $n<2m$, the derivatives of $g$ are constants by
\eqref{form} and $g_{11}=0$. Make a linear change fixing $X_1$ so that $\dd g=\dd X_2$.
As $m\deg\beta\le n<2m$, the action has the form
$\sigma f=f+\epsilon$, $\sigma g=g+a_0f+b_0$.
Consequently $J_F$ is lower unitriangular. Put $D_0=m+n-2$,
$S=\sigma^2$, $R=\sigma^4$, $T=S-1$ and $L=K+Kf+Kf^2$.
Then $T$ commutes with $\partial_{X_2},\partial_{X_3}$, $R$ commutes
with all three derivatives and fixes $B$ pointwise. Also $Tg$ is constant.

\smallskip\noindent\emph{Two elementary observations.}
Write $V_{<2m}=V_{2m-1}$. For $n>m$ we have
\begin{equation}\label{eq:shortplane}
 V_{<2m}\cap\ker\partial_{X_3}=K+Kf+Kg.
\end{equation}
Indeed, for $u$ on the left, $u_{12}$ is a square of orbit degree below
$2m$, hence a constant $c$. The derivatives of $u-cfg$ are then
squares, since all second derivatives vanish. Their orbit degrees
are below $2m$, as $(fg)_1=g$ and $(fg)_2=f$, so they are constant too.
Hence $u=cfg+af+bg+w^2$ with $\mu(w)\le(m+n)/2<n$, so $w$ is affine
in $f$. As $m+n>2m$, we get $c=0$ and $w$ constant.

Suppose $|\sigma|\ge32$, so $|R|\ge8$. By Lemma~\ref{large}
there is a polynomial moved by $R$ in $V_{D_0}$. Hence $m\ge2$, since
$m=1$ would give $n=1$ and $D_0=0$.
For the second observation take any $e\ge n$ and put $W=\Ncal\cap V_e$.
Write $\Delta=\sigma-1$, so $T=\Delta^2$. If $W$ satisfies
$\Delta W\subseteq L$, then $TW\subseteq K$ since $\Delta L\subseteq K$.
For any $u\in V_e$ with $u_3$ constant and $u_2\in L$, the chain rule gives
$(\Delta u)_3=0$ and $(\Delta u)_2=\Delta u_2+(J_F)_{32}\sigma u_3\in K$.
Thus $\Delta u\in Kg+W$, so $Tu\in L$ and $T^2u=0$.

For arbitrary $v\in V_e$ we have $v_{23}\in W$, hence $Tv_{23}\in K$.
Since $(Tv_3)_3=0$ and $(Tv_3)_2=Tv_{23}$, we get $Tv_3\in Kg+W$
and $T^2v_3\in K$. Moreover $(Tv_2)_2=0$ and $(Tv_2)_3=Tv_{23}\in K$,
so the preceding observation gives $T^2v_2\in L$.
Apply it once more to $T^2v$ to obtain
\begin{equation}\label{eq:eightfix}
 \Delta(\Ncal\cap V_e)\subseteq L\quad\Longrightarrow\quad T^4V_e=0.
\end{equation}

\smallskip\noindent\emph{A third invariant.}
Choose $w$ of least orbit degree $l$ with $w_3\ne0$.
We claim that $l\le D_0$ and that $w$ may be chosen fixed by $R$.
For $u\in\Ncal\cap V_{D_0}$, $u_1=c^2$ with $\mu(c)<n$ and
$\mu(c)<2m$, so $c$ is affine in $f$. Therefore $(\sigma-1)u$ has
constant differential proportional to $\dd f$. Subtracting the
corresponding multiple of $f$ leaves a square with root of orbit
degree below $\min\{n,2m\}$. Thus $\Delta u\in L$, and our second
observation applies at $e=D_0\ge n$.

If $v\in V_{D_0}$ has $v_3$ constant, then $v_2\in\Ncal$.
If $v_2\notin L$, we have $v_{12}=\alpha f^2+\beta_0$ with $\alpha\ne0$, since
otherwise $v_2$ minus a multiple of $f$ would be a square with root
of orbit degree below $\min\{n,2m\}$. As $v_{11}=v_{13}=0$,
the polynomial $v_1-v_{12}g$ has zero differential. Thus
\[
 v_1=(\alpha f^2+\beta_0)g+b^2,\qquad \mu(b)=m+n/2<2m .
\]
Indeed $\mu(v_{12}g)=2m+n$ by \eqref{lin} and $\mu(v_1)<2m+n$.
Here $D_0\ge2m+2$ by $v_{12}$, so $n>m$. Since $\mu(b)>n$,
\eqref{eq:shortplane} gives $b_3\ne0$.
Take $v\in V_{D_0}$ moved by $R$. If $v_3\ne0$, then $l\le D_0$.
Otherwise $v_2\notin L$ by the observation above, and $b$ gives
$l<2m\le D_0$ as well.

By minimality, $(w_i)_3=0$ for every $i$. Thus $w_3$ is a square
with root affine in $f$ by the same degree bound.
If $\epsilon=0$, then $S$ fixes $\Ncal\cap V_{D_0}$ pointwise
(indeed $(\sigma-1)u$ above is a square in $K[f]$).
Both $w_2$ and $w_3$ lie there, so $Tw\in\Ncal\cap V_{D_0}$ and
$Rw=w$.
If $\epsilon\ne0$, replacing $w$ by $(\sigma-1)w$ if necessary gives
$w_3$ constant and nonzero, since $\partial_{X_3}$ commutes with
$\sigma$ and the difference of a nonconstant affine square in $f$
is a nonzero constant. We cannot have $w_2\notin L$, since
the preceding calculation would then give $l\ge2m+2$ and
$b_3\ne0$ with $\mu(b)<2m$. Thus $Rw=w$ in this case too.

Set $D=m+n+l-3$ and $P=R-1=T^2$. Since $\Jac(f,g,w)=w_3\ne0$
and $|R|\ge8$, Lemma~\ref{lem:crit} gives $P^7V_D\ne0$.

\smallskip\noindent\emph{The case $D<4m$.}
We show that the seventh power vanishes by pairing terms in the
three derivative directions. On $V_{<2m}$ the operator $T$
kills $\Ncal\cap V_{<2m}\subseteq K+Kf$. Indeed, if $a$ lies in this
intersection, $a_1$ is a square of orbit degree below $2m$ and therefore
constant, and so is $a-a_1f$.
For arbitrary $a\in V_{<2m}$ with $a_{23}=0$, both $a_2,a_3$
lie in this intersection, so $Ta$ does too. Thus $P=T^2$ kills the kernel of $\partial_{X_2}\partial_{X_3}$
on $V_{<2m}$. Since $a_2,a_3$ always belong to this kernel,
$P(V_{<2m})\subseteq K+Kf$.
The common kernel $Z$ of all three derivatives on $V_D$ consists of
squares with roots of orbit degree below $2m$.
Hence $C=PZ\subseteq K+Kf^2$ and $PC=0$.

For $b\in V_D$ with $b_i\in C$ for all $i$, we have $Pb\in Z$.
Thus $P^2b\in C$ depends linearly on $(b_1,b_2,b_3)$, since $P^2Z=0$.
When $\dim C=2$ this map vanishes on all constant triples.
Indeed some $z^2\in Z$, necessarily with $\mu(z)\le D/2$,
must satisfy $z_{123}\ne0$. Otherwise each $z_{23}$ would be a
square of orbit degree below $2m$, hence constant. As $P$ kills
the kernel of $\partial_{X_2}\partial_{X_3}$ on this space of roots,
its image would have dimension at most one. Since $P(z^2)=(Pz)^2$,
the same would hold for $C$.
Now $z_{123}$ is a nonzero constant, since it is a square of orbit
degree below $2m$. Thus $z_{12}/z_{123}\in V_D$ has differential
$\dd X_3$ and is killed by $P$. Together with $f,g$ it realizes all
constant triples in $V_D$ since $f^2\in C$ gives $D\ge2m$ in this case.
The linear map is defined on the subspace of $C^3$ formed by the triples
$(b_1,b_2,b_3)$ that occur, which contains $K^3$ if $\dim C=2$.
Extending it to $C^3$, we get
\[
 P^2b=\sum_{i=1}^3M_i(b_i),\qquad M_i\in\operatorname{End}_K(C),
\]
with $M_i(1)=0$ if $\dim C=2$.
For $v\in V_D$ all third derivatives of $Pv$ belong to $C$. Indeed
$v_{iij}=0$, and $v_{123}$ has zero differential, so $v_{123}\in Z$.
Apply the formula first to the second derivatives of $Pv$, then to
the first derivatives of $P^3v$, and finally to $P^5v$. This gives
\[
 P^7v=\sum_{(i,j,k)}M_i M_j M_k(Pv_{123}),
\]
where the sum is over permutations of $(1,2,3)$. For $\dim C\le1$
the maps commute. For $\dim C=2$, $M_j,M_k$ commute on the
one-dimensional quotient $C/K$, and $M_i$ kills $K$.
Thus the terms cancel in pairs in either case, a contradiction.

\smallskip\noindent\emph{The case $D\ge4m$.}
We now use only the last two derivatives. We have
$l\ge3m-n+3>3m/2$ and $n>m$
since $l\le D_0$. Put $E=(D+m-1)/2<3m$ and take
$u=c_0^2+fc_1^2\in\Ncal\cap V_E$. We have
$\mu(c_1)<3m/2<l$, so $c_1\in K+Kf+Kg$ by \eqref{eq:shortplane}.
If the coefficient of $g$ is nonzero, then $\mu(c_1)=n$, and
$m+2n>E$ since $E\le n+3m/2-3$.
Thus $\mu(c_0)=m/2+n$. If $n<3m/2$, this is below $2m$ and
\eqref{eq:shortplane} forces $l\le m/2+n$. If $n=3m/2$, we already
have $\mu(c_1)<n$. In the former case $l\ge3m-n+3$ implies
$n>5m/4$, so $E\le 5m/4+n-2<2n$, contradicting $2n=\mu(u_1)\le E-1$.
Therefore $c_1$ is affine in $f$. Then $\mu(c_0)\le3m/2<l$,
and \eqref{eq:shortplane} gives $c_0\in K+Kf+Kg$.
It follows that $\Delta u\in L$, since $\Delta c_0\in K+Kf$ and
$\Delta(fc_1^2)\in L$. We have $E\ge(5m-1)/2\ge n$ since $D\ge4m$ and
$n\le3m/2$. By \eqref{eq:eightfix} with $e=E$,
$R^2=1+T^4$ fixes $V_E$. Now \eqref{extract} shows that $R^2$ fixes
$\Ncal\cap V_D$. Lemma~\ref{nil}, applied to $R^2-1=(R-1)^2$ and the
two derivatives $\partial_{X_2},\partial_{X_3}$, gives $(R-1)^6=0$ on
$V_D$, a contradiction.
\end{proof}

\section*{Acknowledgments}
This research was supported by the AGH University of Krakow within a subsidy of the Polish Ministry of Science and Higher Education (grant no. 16.16.420.054).
This work was supported in part by a grant providing access to OpenAI models through the ChatGPT for Academic Researchers program.

\smallskip\noindent\emph{Use of generative AI.}
The authors used Claude (Anthropic) and ChatGPT (OpenAI) as auxiliary tools for mathematical exploration. They were used to discuss ideas and to look for simpler arguments in some of
the proofs, to check computations symbolically, to verify bibliographic data, and for
editorial work on the text. ChatGPT also helped develop some of the arguments in
Section~\ref{sec:extremal} and in Appendices~\ref{third} and~\ref{app:two}. The authors reviewed and verified the mathematical content and take full responsibility for the final manuscript.

\end{document}